\documentclass[12pt]{article}
\usepackage[margin=0.8in]{geometry}
\usepackage[T1]{fontenc}
\usepackage{lmodern}
\usepackage{microtype}
\usepackage{amsmath,amssymb,amsthm,mathtools,bm}
\usepackage{booktabs,array,enumitem}
\usepackage{xcolor,hyperref}
\usepackage{graphicx,subcaption}
\usepackage{placeins}
\usepackage[ruled]{algorithm2e}
\SetAlgoNoLine
\DontPrintSemicolon

\usepackage{cleveref}
\hypersetup{colorlinks=true,linkcolor=blue!45!black,citecolor=blue!45!black,
urlcolor=blue!45!black}
\numberwithin{equation}{section}
\newtheorem{definition}{Definition}[section]
\newtheorem{lemma}[definition]{Lemma}
\newtheorem{proposition}[definition]{Proposition}
\newtheorem{theorem}[definition]{Theorem}
\newtheorem{corollary}[definition]{Corollary}

\newtheorem{assumption}[definition]{Assumption}

\newcommand{\R}{\mathbb{R}}

\newcommand{\1}{\mathbf 1}

\newcommand{\grad}{\nabla}
\newcommand{\diag}{\operatorname{diag}}
\newcommand{\od}{\odot}
\newcommand{\norm}[1]{\left\lVert #1\right\rVert}
\newcommand{\ang}[2]{\left\langle #1,#2\right\rangle}

\newcommand{\argmin}{\operatorname*{arg\,min}}

\newcommand{\nn}{\mathbb{N}} %Nonnegative integers
\newcommand{\erl}{\left(-\infty , +\infty\right]} %Extended real line
\newcommand{\dom}[1]{\mathrm{dom}\,{#1}} %Domain
\newcommand{\cdom}[1]{\overline{\mathrm{dom}\,{#1}}} %Closure of the Domain
\newcommand{\act}[1]{\left\langle {#1} \right\rangle} %The value of 1
\newcommand{\intdom}{\ensuremath{\operatorname{int}\operatorname{dom}}\,}
\newcommand{\barc}{\overline{C}}

\definecolor{miared}{rgb}{0.7,0.15,0}
\definecolor{miablue}{rgb}{0.058,0.047,.596} 
\definecolor{mygreen}{rgb}{0.058,.596,0.047}

\newcommand{\PPP}{\mathcal{P}}

\title{\bfseries Variable Bregman proximal gradient\\ algorithms and applications}
\author{Mahesh Chandra Mukkamala\thanks{Department of Mathematics and Computer Science,  Saarland University,  Germany, E-mail: \texttt{mukkamala@math.uni-sb.de}}  \quad\quad  Peter Ochs\thanks{Department of Mathematics and Computer Science,  Saarland University,  Germany, E-mail: \texttt{ochs@cs.uni-saarland.de}}}
\date{}
\begin{document}
\maketitle
\begin{abstract}
We consider problems whose smooth part contains squared bilinear couplings $\langle r,b\rangle^2$, where $r$ and $b$ depend linearly on two different blocks of variables. Such couplings arise in the Ambrosio--Tortorelli (AT) approximation of the Mumford--Shah functional and in matrix factorization, and their gradients are not Lipschitz continuous. Bregman proximal gradient methods with a fixed kernel can handle them, but the kernel must dominate the curvature on the whole domain, which leads to large quartic terms, short steps and coupled subproblems. We construct anchor-dependent kernels that majorize such couplings globally, follow their curvature at the current iterate, and are separable in the two blocks. To use them, we study variable Bregman proximal gradient methods with a fixed kernel scale or a scale chosen by backtracking, which contain the method of \cite{ACCPS2026} for convex nonsmooth terms as a special case, and prove global convergence to a critical point also for nonconvex nonsmooth terms. On Poisson image reconstruction with AT edge regularization and on $\ell_0$-regularized nonnegative matrix factorization, both variable-kernel methods reach lower objective values than Bregman proximal gradient with a fixed kernel, and the backtracking variant also reaches lower values than alternating block methods.
\end{abstract}

\section{Introduction}\label{sec:intro}

We consider non-smooth non-convex optimization problems with the following structure:
\begin{equation}\label{eq:optimization_problem}
    (\PPP)\qquad \inf_{x\in\overline C}\Psi(x)\,,\quad \Psi(x) := f(x) + g(x)\,,
\end{equation}
where $C\subset\R^d$ is an open convex set, $g$ is smooth on $C$, $f$ may be
nonsmooth, and both may be nonconvex; the precise assumptions are given in
Section~\ref{sec:bregman_framework}. In Poisson inverse problems \cite{BBT16,ACCPS2026},
quadratic inverse problems \cite{BSTV18} and matrix factorization
\cite{MO2019a,TV2020}, the gradient of $g$ is not Lipschitz continuous, so
the descent lemma $D_g(x,y)\leq\frac L2\|x-y\|^2$, on which the classical
proximal gradient method relies, does not hold; here
$D_\phi(x,y):=\phi(x)-\phi(y)-\langle\nabla\phi(y),x-y\rangle$ denotes the
Bregman distance of a differentiable function $\phi$. Relative smoothness
\cite{BBT16,LFN18,BSTV18} replaces the squared Euclidean distance in this
bound by the Bregman distance of a convex kernel $h$ adapted to $g$:
\begin{equation}\label{eq:relative_smoothness}
    D_g(x,y)\leq L D_h(x,y)\,,\quad\forall\, x,y\in C\,.
\end{equation}
For $h=\frac12\|\cdot\|^2$ this is the descent lemma. Condition
\eqref{eq:relative_smoothness} underlies the Bregman proximal gradient (BPG)
method \cite{BSTV18}. Since $h$ in \eqref{eq:relative_smoothness} does not depend on $y$, it must
dominate the curvature of $g$ on all of $C$, which can overestimate the
curvature near the current iterate and force short steps. To adapt to the local curvature, \cite{MPSB25,ACCPS2026} use a kernel $h_y$
that depends on $y$, with $D_g(x,y)\leq D_{h_y}(x,y)$, so the scale of each $h_y$
is fixed in advance. However, such a choice of the scale of $h_y$ is
typically conservative and may result in short steps. We therefore let the family $(h_y)_{y\in C}$ fix only the shape of the
kernels and leave a single scale $L$ free, which can then be set as a step size
or estimated by backtracking: we call $g$ \emph{uniformly $L$-smooth relative to $(h_y)_{y\in C}$} if, for some
$L>0$ common to all $y$,
\begin{equation}\label{eq:variable_descent_lemma}
    D_g(x,y)\leq L D_{h_y}(x,y)\,,
    \quad\forall\, x,y\in C\,.
\end{equation}
Taking $y=x^k$ in \eqref{eq:variable_descent_lemma} gives an upper model of
$g$ at each iterate, which leads to the \emph{variable Bregman
proximal gradient} (VBPG) method $x^{k+1}\in T_\tau(x^k)$ with
$\tau\in(0,1/L)$ and
\begin{equation}\label{D:OperT}
    T_\tau(x):=\argmin_{u\in\overline C}\left\{ f(u) + g(x) + \act{\nabla g(x) , u - x} + \frac{1}{\tau} D_{h_x}(u , x) \right\},\qquad \tau>0.
\end{equation}
For convex $f$, this is the method of \cite{ACCPS2026} with kernel
$\tau^{-1}h_{x^k}$. If $L$ is unknown, or known only as a
conservative bound, \emph{VBPG with backtracking} (VBPG-WB) estimates it in
each iteration: it computes a trial point $u^k\in T_{1/(L_k+\epsilon)}(x^k)$
for a trial scale $L_k$, and increases $L_k$ until
$D_g(u^k,x^k)\leq L_kD_{h_{x^k}}(u^k,x^k)$.  We apply VBPG and VBPG-WB to two problems whose smooth parts contain squared
bilinear couplings $\langle r,b\rangle^2$, where $r$ and $b$ depend linearly on
two different blocks of variables. Such a coupling is quartic, so its
gradient is not Lipschitz continuous and the classical descent lemma does
not apply. Bregman distances can address this, but a fixed kernel
must contain large quartic terms to dominate the curvature of the coupling. This has two drawbacks: near the current iterate, the
curvature of the kernel can far exceed that of the coupling, which leads to
short steps, and it mixes the two blocks, so every BPG subproblem must be solved
in both blocks jointly. In Section~\ref{sec:pat_separable} we construct anchor-dependent kernels $h_y$
that avoid both drawbacks: they adapt to the curvature of the coupling at $y$
and are separable in the two blocks. Our first application of these kernels
is Poisson image reconstruction with Ambrosio--Tortorelli (AT) edge
regularization \cite{AT90,MS89} that involves the following objective:
\begin{equation}\label{eq:poisson_at_objective_intro}
    \inf_{w\in[0,\infty)^N,\;z\in[0,1]^N}
    \Big\{
    \lambda\sum_{\ell=1}^M\mathcal D_{\mathrm{KL}}\bigl(Y_\ell,(Bw)_\ell\bigr)+\sum_{j=1}^2\|z\od D_jw\|^2
    +\gamma\varepsilon\sum_{j=1}^2\|D_jz\|^2
    +\frac{\gamma}{4\varepsilon}\|z-\1\|^2
    \Big\},
\end{equation}
where $w\in\R^N$ is the image with $N$ pixels, $z\in[0,1]^N$ is the edge
field ($z_i\approx0$ at edges, $z_i\approx1$ elsewhere), $Y\in\R^M$ are observed Poisson
counts, $B\in\R^{M\times N}$ is a blur operator, $\mathcal D_{\mathrm{KL}}$ is
the Kullback--Leibler divergence, $D_1,D_2$ are horizontal and vertical
finite differences, $\od$ is the componentwise product and
$\lambda,\gamma,\varepsilon>0$ are parameters. This model recovers an
image and its edges jointly from low-light data, as in fluorescence
microscopy and astronomy \cite{BBDV09}, and its coupling has $r=(D_jw)_i$ and $b=z_i$.
The second application is $\ell_0$-regularized nonnegative matrix factorization (NMF)
\cite{Lee99,Hoyer04}:
\begin{equation}\label{eq:nmf_objective_intro}
    \inf_{W\in\R_+^{n_1\times R},\;Z\in\R_+^{n_2\times R}}
    \Big\{
    \frac12\norm{Y-WZ^\top}_F^2
    +\beta_W\norm{W}_0+\beta_Z\norm{Z}_0
    +\frac\mu2\bigl(\norm{W}_F^2+\norm{Z}_F^2\bigr)
    \Big\},
\end{equation}
where $Y\in\R^{n_1\times n_2}$ is a data matrix, $W\in\R_+^{n_1\times R}$ and
$Z\in\R_+^{n_2\times R}$ are nonnegative factor matrices whose product
$WZ^\top$ approximates $Y$ with rank at most $R$, $\norm{\cdot}_0$ counts nonzero entries,
and $\beta_W,\beta_Z,\mu>0$ are parameters. NMF yields interpretable
parts-based representations of nonnegative data such as images, text and
spectra, the $\ell_0$ penalties make the factors sparse, and its coupling
has $r=w_i$ and $b=z_j$, the rows of $W$ and $Z$.

Our contributions are as follows.
\begin{itemize}
    \item \emph{Separable anchor-dependent kernels.} For generic squared bilinear couplings
    $\sum_k\langle A_kw,B_kz\rangle^2$, we construct kernels that majorize
    the coupling globally, follow its curvature at the anchor and are
    separable in $w$ and $z$ (Proposition~\ref{prop:bilinear}). These
    kernels make the VBPG and VBPG-WB updates efficient to compute, since it splits into
    independent problems in $w$ and $z$.
    \item \emph{Backtracking and convergence.} In every iteration, the
    backtracking search of VBPG-WB stops after finitely many increases, and
    the objective decreases sufficiently
    (Proposition~\ref{prop:descent}).
    Extending \cite{ACCPS2026} with the argument of \cite{BSTV18}, we show
    that VBPG and VBPG-WB with exact updates converge to a critical point,
    also for nonconvex $f$
    (Theorem~\ref{thm:variable_bregman_convergence},
    Corollary~\ref{cor:fixed_step_vbpg}).
    \item \emph{Applications.} Based on the anchor-dependent kernels for the
    bilinear couplings, we build adaptive kernels for
    \eqref{eq:poisson_at_objective_intro}, combined with the Poisson majorant
    Maj-6 of \cite{ACCPS2026}, and for \eqref{eq:nmf_objective_intro}. We verify the
    convergence assumptions and construct fixed-kernel BPG baselines.
    \item \emph{Experiments.} In both applications, VBPG and
    VBPG-WB reach lower objective values than BPG, and
    VBPG-WB reaches lower objective values than the alternating methods
    BPALM, A-BPALM \cite{AHGP2021}, BMME \cite{HPGAP2022}, TITAN
    \cite{HPG2023}, and on NMF also PALM \cite{BST14}.
\end{itemize}

\section{Related work}\label{sec:related_work}

\paragraph{Bregman and variable metric methods.}
Relative smoothness \cite{BBT16,LFN18} and $L$-smooth adaptability
\cite{BSTV18} led to BPG and its inertial \cite{MOPS2020} and model-based
\cite{OFB19,MFO2022} variants; anisotropic smoothness \cite{LP2025} is a
dual-space alternative. In BPG and its variants, the kernel is fixed and is only scaled by the step
size. Variable metric methods \cite{CV14,CPR16,Ochs16b}, in contrast, adapt
the metric in every iteration, but the metric is quadratic and therefore
cannot follow curvature that blows up at the boundary. The method
of \cite{FTT2026} takes as metric the Hessian of a fixed kernel at the
current iterate and combines it with an Armijo line search, which avoids
global relative smoothness.
Iteration-dependent Bregman distances combine a non-quadratic
kernel, as in BPG, with a kernel that changes in every iteration, as in
variable metric methods. They appear in block coordinate methods
\cite{HY16} and in the model-based framework of \cite{OFB19}; for
majorization--minimization, they were introduced in \cite{RSCCP22}.
The analysis of \cite{MPSB25} covers convex $f$ and $g$, and that of
\cite{ACCPS2026} covers convex nonsmooth $f$ and possibly nonconvex smooth
$g$. Neither covers nonconvex $f$. For convex $f$ and with the full step, such methods are special
cases of the method of \cite{OFB19}, which combines a convex model with an
Armijo line search.
Backtracking on the relative smoothness constant, as in VBPG-WB, was used
with a fixed kernel in \cite{MOPS2020}.

\paragraph{Poisson inverse problems and the AT model.}
The Kullback--Leibler data term is classically minimized by the EM or
Richardson--Lucy iteration \cite{richardson1972bayesian,SV82,DLR77}, usually
combined with regularization such as total variation \cite{ZBZB09}; see
\cite{BBDV09} for a review. It is relatively smooth with respect to Burg's
entropy \cite{BBT16}, which makes Bregman methods a natural choice
\cite{BBT16,ACCPS2026}. Mumford--Shah and AT models \cite{MS89,AT90} are
typically minimized by alternating between image and edge field
\cite{FPC20}, as in PALM \cite{BST14}. However, PALM requires a Lipschitz continuous
block gradient, which fails for the image block with Poisson data when
the edge field is fixed. Bregman alternating methods such as BPALM
\cite{AHGP2021} can be used instead. BPG and VBPG variants with appropriate kernel choices can also be used.

\paragraph{Sparse NMF.}
NMF \cite{Lee99,Cichocki09} with sparsity penalties \cite{Hoyer04} is
commonly solved by PALM \cite{BST14}, its inertial variant
iPALM \cite{PS16}, its Bregman extension BPALM
\cite{AHGP2021}, and the inertial block methods BMME \cite{HPGAP2022} and
TITAN \cite{HPG2023}. BPG, which updates both factors jointly instead of
alternating, was applied to NMF in \cite{MO2019a} with a fixed
quartic kernel in $(W,Z)$. We replace this kernel by an anchor-dependent
kernel that is separable in $W$ and $Z$, so that every subproblem splits into
independent problems for the rows of $W$ and $Z$.

\section{Variable Bregman proximal gradient}
\label{sec:bregman_framework}
We introduce VBPG and VBPG-WB for anchor-dependent kernels and prove their
convergence. Let $C\subset\R^d$ be nonempty, open and convex. Following
\cite{BSTV18}, we denote by $\mathcal G(C)$ the class of \emph{kernel
generating distances} on $C$, that is, of proper, lower semicontinuous and
convex functions $h:\R^d\to\erl$ that satisfy $\dom h\subset\barc$,
$\dom{\partial h}=C$, and $h$ is $C^1$ on $\intdom h\equiv C$. For simplicity, we call any
$h\in\mathcal G(C)$ a \emph{kernel}. The associated \emph{Bregman
distance} is
$D_h(x,y)$ for $x\in\dom h$,
$y\in C$, as defined after~\eqref{eq:optimization_problem}. We study problem \eqref{eq:optimization_problem} under the
following assumptions.

\begin{assumption}\label{A:AssumptionA}
\begin{enumerate}[label=(\roman*),nosep,leftmargin=*]
\item For every $y\in C$, the kernel $h_y$ belongs to $\mathcal G(C)$ and
satisfies $\cdom{h_y}=\barc$.
\item $f:\R^d\to\erl$ is proper and lower semicontinuous, possibly
nonconvex, with $\dom f\cap C\neq\emptyset$.
\item $g:\R^d\to\erl$ is proper, lower semicontinuous, possibly
nonconvex, continuously differentiable on $C$, and $\dom h_y\subset\dom g$
for every $y\in C$.
\item $v(\PPP):=\inf_{\barc}\Psi>-\infty$.
\end{enumerate}
\end{assumption}

\subsection{Relative smoothness}
Our methods replace $g$ by an upper model built from a kernel
$h_y$ that depends on the current iterate $y$, the \emph{anchor}. We first
recall relative smoothness, in which a single kernel $h$ is used for all
anchors (Definition~\ref{D:relative_smoothness}), and then introduce its
anchor-dependent counterpart, in which the kernel $h_y$ may change with $y$
(Definition~\ref{D:variable_relative_smoothness}). Relative
smoothness was introduced for convex $g$ in \cite{BBT16,LFN18}
as the upper bound $D_g(x,y)\leq LD_h(x,y)$  with a fixed kernel $h$. For nonconvex $g$,
\cite{BSTV18} additionally require the lower bound $-LD_h(x,y)\leq
D_g(x,y)$. We use only the upper bound, since it alone gives the majorant of $g$ on which our methods rely.

\begin{definition}[Relative smoothness]\label{D:relative_smoothness}
Let $g\in C^1(C)$, $h\in\mathcal G(C)$ and $L>0$. Then $g$ is
\emph{$L$-smooth relative to $h$ on $C$} if $Lh-g$ is convex on $C$.
\end{definition}

\begin{lemma}\label{lem:relative_smoothness_equiv}
The function $g$ is $L$-smooth relative to $h$ on $C$ if and only if
$D_g(x,y)\leq LD_h(x,y)$ for all $x,y\in C$.
\end{lemma}
The proof is given in Appendix~\ref{app:proof:lem:relative_smoothness_equiv}.
We now let the kernel depend on the anchor.

\begin{definition}\label{D:variable_relative_smoothness}
Let $(h_y)_{y\in C}\subset\mathcal G(C)$ and $L>0$. Then $g$ is
\emph{uniformly $L$-smooth relative to $(h_y)_{y\in C}$} if
\begin{equation}\label{eq:uniform-relative-bound}
    D_g(x,y)\leq L\, D_{h_y}(x,y)\,,\quad\forall\, x, y\in C\,.
\end{equation}
\end{definition}

Note that the anchor $y$ enters \eqref{eq:uniform-relative-bound} twice: as
the index of the kernel $h_y$ and as the point at which both $g$ and
$h_y$ are linearized. Thus each kernel $h_y$ only has to bound $D_g(\cdot,y)$ at its
own anchor; no bound on $D_g(x,y')$ by $D_{h_y}(x,y')$ is required for
$y'\neq y$. 
For $h_y\equiv h$ this is $L$-smoothness relative to $h$. The constant
can be absorbed into $\widehat h_y:=Lh_y$, which gives the one-sided
majorant inequality of \cite{MPSB25,ACCPS2026}; we keep $L$ separate
because it acts as an inverse step size and is the quantity estimated by
backtracking.

The bound \eqref{eq:uniform-relative-bound} holds only for $x\in C$, whereas
the iterates are computed by minimizing over $\barc$. The next proposition
extends it to all $u\in\barc$. Thus, for $\tau\leq1/L$ and
each $x\in C$, the model
\[
    u\mapsto f(u)+g(x)+\langle\nabla g(x),u-x\rangle+\tfrac1\tau D_{h_x}(u,x)
\]
lies above $\Psi$ on $\barc$, equals $\Psi$ at $u=x$, and is what VBPG methods minimize.

\begin{proposition}[Uniform upper model]\label{prop:uniform_upper_model}
Under Assumption~\ref{A:AssumptionA}, let $g$ be uniformly $L$-smooth
relative to $(h_y)_{y\in C}$, and set $D_{h_x}(u,x)=+\infty$ for
$u\notin\dom h_x$. Then, for all $x\in C$ and $u\in\barc$,
\begin{equation}\label{eq:uniform_upper_model}
    g(u)\leq g(x)+\langle\nabla g(x),u-x\rangle+L D_{h_x}(u,x),
\end{equation}
and hence, for $\tau\in(0,1/L]$,
$\Psi(u)\leq f(u)+g(x)+\langle\nabla g(x),u-x\rangle+\tau^{-1}D_{h_x}(u,x)$,
with equality at $u=x$.
\end{proposition}
The proof is given in Appendix~\ref{app:proof:prop:uniform_upper_model}.

\subsection{Variable Bregman proximal gradient methods}

Our methods are built on the Bregman proximal mapping $x\mapsto T_\tau(x)$ in
\eqref{D:OperT}, whose kernel $h_x$ depends on the current point $x$.

\begin{assumption}\label{A:AssumptionB}
\begin{enumerate}[label=(\roman*),nosep,leftmargin=*]
\item For every $y\in C$ and $\tau>0$, $h_y+\tau f$ is supercoercive.
\item The mapping satisfies $T_\tau(x)\subset C$ for all $x\in C$ and $\tau>0$.
\item The function $g$ is uniformly $L$-smooth relative to $(h_y)_{y\in C}$ for some
$L>0$.
\end{enumerate}
\end{assumption}

Up to an affine term, the objective in \eqref{D:OperT} is
$\tau^{-1}(h_x+\tau f)$, so (i) makes $T_\tau(x)$ nonempty; (ii) keeps
the minimizers in $C$ \cite{BSTV18}. VBPG (Algorithm~\ref{alg:variable_bpg})
iterates $x^{k+1}\in T_\tau(x^k)$ with fixed $\tau<1/L$; for $h_y\equiv h$
it is BPG \cite{BSTV18}. For convex $f$, the objective in \eqref{D:OperT} is the majorant of
\cite{ACCPS2026} with the kernel $\tau^{-1}h_x$, so VBPG coincides with
their method, and with that of \cite{MPSB25} if $g$ is also convex. VBPG-WB (Algorithm~\ref{alg:variable_bpg_backtracking}) does
not need $L$. In iteration $k$, it sets the trial scale
$L_k=L_{\mathrm{init}}$ and computes the trial point
$u^k\in T_{\tau_k}(x^k)$ with $\tau_k=1/(L_k+\epsilon)$. As long as
$D_g(u^k,x^k)>L_kD_{h_{x^k}}(u^k,x^k)$, i.e., the bound
\eqref{eq:uniform-relative-bound} fails at $u^k$, it multiplies $L_k$ by
$\eta>1$ and recomputes $u^k$; then it sets $x^{k+1}=u^k$. The accepted step is a step of the method of
\cite{ACCPS2026} with the kernel $(L_k+\epsilon)h_{x^k}$, so backtracking
selects the scale of the kernel in every iteration. Since the
kernel $h_{x^k}$ changes with the iterate in both methods, we refer to VBPG
and VBPG-WB as \emph{variable-kernel methods}, in contrast to BPG with a
fixed kernel.

\begin{algorithm}[htbp]
\caption{Variable BPG (VBPG)}
\label{alg:variable_bpg}
\KwIn{$x^0\in C\cap\dom f$ and $\tau\in(0,1/L)$.}
\For{$k=0,1,\ldots$}{$x^{k+1}\in T_{\tau}(x^k)$\;}
\end{algorithm}
\vspace{-6pt}
\begin{algorithm}[htbp]
\caption{Variable BPG with Backtracking (VBPG-WB)}
\label{alg:variable_bpg_backtracking}
\KwIn{$x^0\in C\cap\dom f$, $L_{\mathrm{init}}>0$, $\eta>1$, $\epsilon>0$.}
\For{$k=0,1,\ldots$}{
    Find the smallest $j\in\nn$ such that $L_k=\eta^jL_{\mathrm{init}}$,
    $\tau_k=1/(L_k+\epsilon)$ and $u^k\in T_{\tau_k}(x^k)$ satisfy
    $D_g(u^k,x^k)\leq L_kD_{h_{x^k}}(u^k,x^k)$\;
    $x^{k+1}=u^k$\;
}
\end{algorithm}

\begin{proposition}[Descent and finite backtracking]
\label{prop:descent}
Let Assumptions~\ref{A:AssumptionA} and~\ref{A:AssumptionB} hold and let
$(x^k)_{k\in\nn}$ be generated by Algorithm~\ref{alg:variable_bpg_backtracking}.
Then:
\begin{enumerate}[label=(\roman*),nosep,leftmargin=*]
\item backtracking stops after at most
$\max\{0,\lceil\log(L/L_{\mathrm{init}})/\log\eta\rceil\}$ increases, and
$L_{\mathrm{init}}\leq L_k\leq\widetilde L:=\max\{L_{\mathrm{init}},\eta L\}$;
\item the objective decreases: $\Psi(x^{k+1})\leq\Psi(x^k)-\epsilon D_{h_{x^k}}(x^{k+1},x^k)$;
\item the sequence $(\Psi(x^k))_{k\in\nn}$ decreases and converges,
$\sum_kD_{h_{x^k}}(x^{k+1},x^k)<\infty$, and, for all $n$,
\[
\min_{i\leq n}D_{h_{x^i}}(x^{i+1},x^i)\leq\frac{\Psi(x^0)-v(\PPP)}{\epsilon(n+1)}.
\]
\end{enumerate}
\end{proposition}
The proof is given in Appendix~\ref{app:proof:prop:descent}.

\subsection{Convergence analysis}
We prove convergence of VBPG and VBPG-WB with the framework of \cite{BSTV18},
which builds on \cite{ABS13, BST14}. The more general abstract
frameworks of \cite{Ochs16b,BOPR23} would also apply and would allow, for
example, inexact updates to be incorporated in a routine way; we focus on a
basic convergence result, for which the framework of \cite{ABS13,BST14}
suffices. Let
$F:\R^d\to\erl$ be proper and lower semicontinuous. A sequence $(x^k)_{k\in\nn}$ is a
\emph{gradient-like descent sequence} for $F$ if there are
$\rho_1,\rho_2>0$ such that the following hold:
\begin{enumerate}[label=(C\arabic*),nosep,leftmargin=*]
\item sufficient decrease:
$\rho_1\norm{x^{k+1}-x^k}^2\leq F(x^k)-F(x^{k+1})$ for all $k$;
\item relative error: there is $w^{k+1}\in\partial F(x^{k+1})$ with
$\norm{w^{k+1}}\leq\rho_2\norm{x^{k+1}-x^k}$ for all $k$;
\item continuity: $\limsup_{j}F(x^{k_j})\leq F(\bar x)$ whenever
$x^{k_j}\to\bar x$.
\end{enumerate}
We show that the iterates of VBPG and VBPG-WB form such a sequence for
$F=\Psi+\delta_{\barc}$.

\begin{assumption}\label{A:AssumptionC}
For every nonempty compact convex $B\subset C$ there are
$\sigma_B,M_B,L_{g,B}>0$ such that, for all $y,u,v\in B$:
\begin{enumerate}[label=(\roman*),nosep,leftmargin=*]
\item $D_{h_y}(u,v)\geq\frac{\sigma_B}{2}\norm{u-v}^2$;
\item $\norm{\nabla h_y(u)-\nabla h_y(v)}\leq M_B\norm{u-v}$, and
$(y,x)\mapsto h_y(x)$ is jointly continuous on $C\times C$;
\item $\norm{\nabla g(u)-\nabla g(v)}\leq L_{g,B}\norm{u-v}$.
\end{enumerate}
\end{assumption}

With a fixed kernel $h$,
\cite{BSTV18,MOPS2020} derive (C1) and (C2) from strong convexity of $h$
and local Lipschitz continuity of $\nabla h$ and $\nabla g$. With
anchor-dependent kernels, \cite{ACCPS2026} assume such bounds along the
generated iterates. We instead assume them for the whole kernel family,
uniformly over all anchors in a compact subset of $C$
(Assumption~\ref{A:AssumptionC}); this admits kernels that are singular at
the boundary of $C$, such as Burg's entropy. Let $\omega(x^0)$ denote the set of limit points of $(x^k)_{k\in\nn}$. For convergence
of the whole sequence we use the Kurdyka--{\L}ojasiewicz (KL) property
\cite{ABS13,BDL06}, the standard tool in nonconvex convergence analysis. It is
mild and satisfied by most functions arising in applications, e.g., all
semialgebraic and subanalytic functions, and in particular by both of our
applications (Sections~\ref{sec:poisson_at} and~\ref{sec:sparse_nmf}).

\begin{theorem}\label{thm:variable_bregman_convergence}
Let Assumptions~\ref{A:AssumptionA}, \ref{A:AssumptionB} and~\ref{A:AssumptionC} hold, and let
$(x^k)_{k\in\nn}$ be a bounded sequence generated by
Algorithm~\ref{alg:variable_bpg_backtracking} with
$\omega(x^0)\subset C$. Set $\widehat\Psi:=\Psi+\delta_{\barc}$. Then:
\begin{enumerate}[label=(\roman*),nosep,leftmargin=*]
\item every limit point of $(x^k)_{k\in\nn}$ is a critical point of $\Psi$;
\item if $\widehat\Psi$ has the KL property on $\dom{\widehat\Psi}$, then
$(x^k)_{k\in\nn}$ has finite length and converges to a critical point
$x^*\in C$ of $\Psi$.
\end{enumerate}
\end{theorem}
The proof is given in Appendix~\ref{app:proof:thm:variable_bregman_convergence}.

\begin{corollary}[Fixed-step VBPG]\label{cor:fixed_step_vbpg}
Let Assumptions~\ref{A:AssumptionA} and~\ref{A:AssumptionB} hold. Then
Algorithm~\ref{alg:variable_bpg} with $\tau\in(0,1/L)$ is
Algorithm~\ref{alg:variable_bpg_backtracking} with
$L_{\mathrm{init}}=L$ and $\epsilon=1/\tau-L$, in which every first trial
is accepted. Hence
$\Psi(x^{k+1})\leq\Psi(x^k)-(1/\tau-L)D_{h_{x^k}}(x^{k+1},x^k)$. If,
in addition, Assumption~\ref{A:AssumptionC} holds, $(x^k)_{k\in\nn}$ is bounded
and $\omega(x^0)\subset C$, then the conclusions of
Theorem~\ref{thm:variable_bregman_convergence} hold for
Algorithm~\ref{alg:variable_bpg}.
\end{corollary}
The proof is given in Appendix~\ref{app:proof:cor:fixed_step_vbpg}.

\section{Anchor-dependent separable kernels for squared bilinear couplings}
\label{sec:pat_separable}

The methods of Section~\ref{sec:bregman_framework} need a kernel family
$(h_y)_{y\in C}$ relative to which the smooth part is uniformly smooth. In
this section we build such kernels for the squared bilinear couplings that
appear in both of our applications, Poisson--AT deblurring
(Section~\ref{sec:poisson_at}) and $\ell_0$-regularized NMF
(Section~\ref{sec:sparse_nmf}). For every anchor $y$, the kernel majorizes the coupling
globally, matches its curvature at $y$ through a quadratic part (allowing
long steps), and is separable in the two blocks (decoupling the
subproblems).

Let $w\in\R^{n_1}$, $z\in\R^{n_2}$, $x=(w,z)$, and
$A_k\in\R^{R\times n_1}$, $B_k\in\R^{R\times n_2}$ for $k=1,\dots,K$. We
consider the squared bilinear coupling
\begin{equation}\label{eq:bilin_C}
    C_{\mathrm{bl}}(w,z):=\sum_{k=1}^K\langle A_kw,B_kz\rangle^2
\end{equation}
and, for $R=1$ with $A_k=a_k^\top$ and $B_k=b_k^\top$, the biquadratic
coupling
\begin{equation}\label{eq:biquad_C}
    C_{\mathrm{bq}}(w,z):=\sum_{k=1}^K(a_k^\top w)^2(b_k^\top z)^2 .
\end{equation}
The AT coupling (Section~\ref{sec:poisson_at}) is biquadratic, and
rank-$R$ matrix factorization (Section~\ref{sec:sparse_nmf}) involves
$R\ge1$. As explained in Section~\ref{sec:intro}, a fixed kernel for these couplings needs
large quartic terms and keeps the blocks coupled
(Section~\ref{subsec:pat_fixed_bpg}). We therefore seek, for every anchor
$y$, a kernel that is adapted to the anchor, globally valid and separable in $w$ and $z$. Let $\Theta=(\theta,\alpha,\varrho,\varrho')\in(0,\infty)^4$ and set
\begin{equation}\label{eq:pat_q_constants}
    \lambda_r:=(1+\alpha)(1+\varrho)+\varrho',\qquad
    \lambda_b:=(1+\alpha)(1+\varrho^{-1})+\varrho'^{-1},\qquad
    \kappa:=\frac{1+\alpha}{2\alpha}.
\end{equation}
For an anchor $y=(u,v)$, write $s=w-u$, $t=z-v$ and define
\begin{equation}\label{eq:bilin_Q}
\begin{aligned}
    Q^{\mathrm{bl}}_{\Theta,y}(w,z)
    &:=\sum_{k=1}^K\Bigl((1+\alpha)(1+\varrho)\langle B_kv,A_ks\rangle^2
      +\varrho'\norm{B_kv}^2\norm{A_ks}^2
      +\kappa\theta^2\norm{A_ks}^4\Bigr)\\
    &\phantom{{}:={}}+\sum_{k=1}^K\Bigl((1+\alpha)(1+\varrho^{-1})
      \langle A_ku,B_kt\rangle^2
      +\varrho'^{-1}\norm{A_ku}^2\norm{B_kt}^2
      +\kappa\theta^{-2}\norm{B_kt}^4\Bigr).
\end{aligned}
\end{equation}
The anchor enters through the weights $B_kv$ and $A_ku$; $\theta$
balances the quartic and $\varrho,\varrho'$ the quadratic curvature of
the two blocks, and $\alpha$ trades quadratic against quartic curvature.

\begin{proposition}[Separable kernels for squared bilinear couplings]
\label{prop:bilinear}
For $\Theta\in(0,\infty)^4$ and $y\in\R^{n_1}\times\R^{n_2}$, the
function $Q^{\mathrm{bl}}_{\Theta,y}$ is convex and separable in $w$ and
$z$, $Q^{\mathrm{bl}}_{\Theta,y}(y)=0$,
$\nabla Q^{\mathrm{bl}}_{\Theta,y}(y)=0$, and
\begin{equation}\label{eq:bilin_bound}
    D_{C_{\mathrm{bl}}}(x,y)\leq D_{Q^{\mathrm{bl}}_{\Theta,y}}(x,y)
    =Q^{\mathrm{bl}}_{\Theta,y}(x)\qquad\text{for all } x.
\end{equation}
\end{proposition}
The proof is given in Appendix~\ref{app:proof:prop:bilinear}.

\begin{corollary}[Biquadratic couplings]
\label{cor:biquadratic}
For $R=1$, $Q^{\mathrm{bl}}_{\Theta,y}$ reduces to
\begin{equation}\label{eq:biquad_Q}
    Q^{\mathrm{bq}}_{\Theta,y}(w,z)
    :=\sum_{k=1}^K\Bigl(\lambda_r(b_k^\top v)^2(a_k^\top s)^2
      +\kappa\theta^2(a_k^\top s)^4
      +\lambda_b(a_k^\top u)^2(b_k^\top t)^2
      +\kappa\theta^{-2}(b_k^\top t)^4\Bigr),
\end{equation}
which has the properties of Proposition~\ref{prop:bilinear} with
$C_{\mathrm{bq}}$ in place of $C_{\mathrm{bl}}$.
\end{corollary}
The proof is given in Appendix~\ref{app:proof:cor:biquadratic}.

For the
scalar interaction $p(r,b)=r^2b^2$ with anchor $(r_0,b_0)$, the kernel is
$\lambda_rb_0^2(r-r_0)^2+\lambda_br_0^2(b-b_0)^2
+\kappa(\theta^2(r-r_0)^4+\theta^{-2}(b-b_0)^4)$.

\section{Application to the Poisson--Ambrosio--Tortorelli model}
\label{sec:poisson_at}

Our first application of the kernels of Section~\ref{sec:pat_separable}
is low-light imaging, e.g., fluorescence microscopy, astronomy or medical
imaging \cite{BBDV09,SV82}, where the observed image consists of
blurred photon counts with Poisson noise. We jointly reconstruct the image
and its edges, so that the image is smooth inside regions and sharp across
edges. The Mumford--Shah model \cite{MS89} formalizes this task, and its AT
approximation \cite{AT90} turns it into a smooth problem in the image and an
edge field. The setting is as follows. The unknown image $w\in[0,\infty)^N$ has $N$ pixels, and
we observe $M$ photon counts $Y\in\R_+^M$. The forward operator
$B=EA\in\R_+^{M\times N}$ consists of a nonnegative blur $A$ and an exposure
$E>0$, and the counts are independent with
$Y_\ell\sim\operatorname{Poisson}((Bw)_\ell)$. Up to constants, the negative
log-likelihood of $w$ is $\sum_{\ell}\mathcal D_{\mathrm{KL}}(Y_\ell,(Bw)_\ell)$,
where, for $y,s\geq0$, the generalized Kullback--Leibler divergence is
understood in the lower semicontinuous sense
\begin{equation}\label{eq:dkl}
    \mathcal D_{\mathrm{KL}}(y,s):=
    \begin{cases}
        y\log(y/s)+s-y, & y>0,\ s>0,\\
        s, & y=0,\ s\geq0,\\
        +\infty, & y>0,\ s=0.
    \end{cases}
\end{equation}
Thus $\mathcal D_{\mathrm{KL}}(0,0)=0$; for $s<0$ we set
$\mathcal D_{\mathrm{KL}}(y,s):=+\infty$. Let $D_1,D_2$ be the horizontal and vertical
finite-difference operators. The AT model adds an edge field $z\in[0,1]^N$
and consists of three terms:
\begin{itemize}[nosep,leftmargin=*]
\item the coupling $\sum_j\norm{z\od D_jw}^2=\sum_{j,i}z_i^2(D_jw)_i^2$ penalizes the
image gradient where $z_i\approx1$ and not at edges, where $z_i\approx0$;
\item the term $\frac{\gamma}{4\varepsilon}\norm{z-\1}^2$ pushes $z$ towards $1$, so
that edges are placed only where the image gradient is large;
\item the term $\gamma\varepsilon\sum_j\norm{D_jz}^2$ makes the edge field smooth.
\end{itemize}
Here $\gamma>0$ weights the edges and $\varepsilon>0$ controls the width of
the transition of $z$ at an edge. Weighting the data term by $\lambda>0$
gives problem \eqref{eq:poisson_at_objective_intro}.
\begin{assumption}[Observation operator]\label{ass:pat_B}
The matrix $B$ is nonnegative and has no zero row, i.e.,
$B_{\ell i}\geq0$ for all $\ell,i$ and $\sum_{i=1}^NB_{\ell i}>0$ for all
$\ell$.
\end{assumption}
These are standard assumptions for Poisson inverse problems
\cite{BBDV09,BBT16}. They imply that $Bu>0$ componentwise
for every $u\in(0,\infty)^N$. To cast \eqref{eq:poisson_at_objective_intro} in the form $(\PPP)$, we
write $x=(w,z)\in\R^N\times\R^N$, put the constraints into the nonsmooth part
and all other terms into the smooth part:
\begin{equation}\label{eq:pat_openC}
    f(x):=\delta_{[0,\infty)^N}(w)+\delta_{[0,1]^N}(z),\qquad
    g(x):=G(w)+C_{\mathrm{AT}}(w,z)+R_{\mathrm{AT}}(z),
\end{equation}
where
\[
\begin{aligned}
    &G(w):=\lambda\sum_{\ell=1}^M\mathcal D_{\mathrm{KL}}(Y_\ell,(Bw)_\ell),\qquad
    C_{\mathrm{AT}}(w,z):=\sum_{j=1}^2\sum_{i=1}^Nz_i^2(D_jw)_i^2,\\
    &R_{\mathrm{AT}}(z):=\gamma\varepsilon\sum_{j=1}^2\norm{D_jz}^2
    +\frac{\gamma}{4\varepsilon}\norm{z-\1}^2
\end{aligned}
\]
are the data term, the coupling and the edge-field regularizer. We take
$C:=(0,\infty)^N\times\R^N$: by Assumption~\ref{ass:pat_B}, $G$ is
continuously differentiable on $C$, but its gradient blows up as
$(Bw)_\ell\downarrow0$ with $Y_\ell>0$, which can happen at the boundary of
$C$; this is why kernels singular at the boundary are needed.

\subsection{An anchor-dependent kernel}
\label{subsec:pat_at_kernel}

Throughout, $y=(u,v)\in C$ denotes the \emph{anchor}, i.e., the current
iterate at which the kernel is built, with image $u$ and edge field $v$,
and $x=(w,z)$ denotes the point at which the kernel is evaluated. The coupling $C_{\mathrm{AT}}(w,z)=\sum_{j=1}^2\sum_{i=1}^N z_i^2(D_jw)_i^2$
is a biquadratic coupling \eqref{eq:biquad_C}: its terms are indexed by
$k=(j,i)$, and the term for direction $j$ and pixel $i$ is
$(a_k^\top w)^2(b_k^\top z)^2$ with $a_k:=D_j^\top e_i$ and $b_k:=e_i$, so
that $a_k^\top w=(D_jw)_i$ and $b_k^\top z=z_i$. Inserting this into Corollary~\ref{cor:biquadratic}  and writing $s:=w-u$ and $t:=z-v$ gives
\begin{equation}\label{eq:pat_Q_split}
    Q_{\Theta,y}(w,z)
    :=\lambda_r\sum_{j=1}^2\norm{v\od D_js}^2
      +\kappa\theta^2\sum_{j,i}(D_js)_i^4
      +\lambda_b\sum_{j,i}(D_ju)_i^2t_i^2
      +2\kappa\theta^{-2}\sum_{i}t_i^4 .
\end{equation}
The anchor enters only through the weights $v_i^2$ and $(D_ju)_i^2$ of the
quadratic terms. The coefficients of the quartic terms do not
depend on the anchor.

\begin{corollary}\label{prop:pat_coupling_bound}
For every anchor $y\in C$, $Q_{\Theta,y}$ is convex, separable in $w$
and $z$, $Q_{\Theta,y}(y)=0$, $\nabla Q_{\Theta,y}(y)=0$, and
\begin{equation}\label{eq:pat_Q_bound}
    D_{C_{\mathrm{AT}}}(x,y)\leq D_{Q_{\Theta,y}}(x,y)=Q_{\Theta,y}(x)\,,
    \quad\forall\, x\in C\,.
\end{equation}
\end{corollary}
The proof is given in Appendix~\ref{app:proof:prop:pat_coupling_bound}.

In the numerical experiments, we use $\alpha=\varrho=\varrho'=1$, i.e.\ $\lambda_r=\lambda_b=5$ and
$\kappa=1$. The data term $G$ is smooth relative to Burg's entropy
$-\sum_i\log w_i$ with constant $L_G=\lambda\sum_\ell Y_\ell$
\cite{BBT16}. This constant is very conservative: it corresponds to
assigning the total photon count to every single pixel. We instead use the
majorant Maj-6 of \cite{ACCPS2026}, which adapts the Burg kernel to the
image part $u$ of the anchor. For an offset $\delta>0$, define the weights
and the weighted Burg entropy
\begin{equation}\label{eq:pat_a}
    a_i(u):=\lambda u_i\left[B^\top\left(\frac{Y}{Bu}\right)\right]_i+\delta,
    \qquad
    h_{\log,u}(w):=-\sum_{i=1}^Na_i(u)\log w_i .
\end{equation}
With $\varphi(t):=t-1-\log t$, they satisfy
\begin{equation}\label{eq:pat_G_bound}
    D_G(w,u)\leq\sum_{i=1}^N a_i(u)\,\varphi\!\left(\frac{w_i}{u_i}\right)
    =D_{h_{\log,u}}(w,u),\qquad w,u\in(0,\infty)^N.
\end{equation}
% Indeed, with the shares $\rho_{\ell i}(u):=B_{\ell i}u_i/(Bu)_\ell$ of the
% pixels in the expected count $(Bu)_\ell$,
% \[
%     D_G(w,u)=\lambda\sum_{\ell=1}^MY_\ell\,
%     \varphi\!\left(\frac{(Bw)_\ell}{(Bu)_\ell}\right)
%     \quad\text{and}\quad
%     \frac{(Bw)_\ell}{(Bu)_\ell}=\sum_{i=1}^N\rho_{\ell i}(u)\frac{w_i}{u_i}.
% \]
% Since $\rho_{\ell i}(u)\geq0$ and $\sum_i\rho_{\ell i}(u)=1$, Jensen's
% inequality for the convex function $\varphi$ bounds $D_G(w,u)$ by
% $\lambda\sum_{\ell,i}Y_\ell\rho_{\ell i}(u)\varphi(w_i/u_i)
% =\sum_i(a_i(u)-\delta)\varphi(w_i/u_i)$. Thus each count $Y_\ell$ is
% distributed among the pixels according to their shares at the anchor, as in
% the ML-EM (Richardson--Lucy) iteration
% \cite{richardson1972bayesian,lucy1974iterative,SV82}, instead of being
% assigned to every pixel. 
The weights satisfy
$\delta\leq a_i(u)\leq\overline a_i:=\lambda\sum_{\ell:B_{\ell i}>0}Y_\ell+\delta$.  For $\mu>0$ we define
\begin{equation}\label{eq:pat_h_adaptive}
h_y(w,z):=-\sum_{i=1}^N a_i(u)\log w_i+\frac\mu2\norm{w}^2
    +Q_{\Theta,y}(w,z)+R_{\mathrm{AT}}(z),
\end{equation}
which is strongly convex with modulus $\min\{\mu,\gamma/(2\varepsilon)\}$.

\begin{proposition}[Uniform upper bound for the Poisson--AT model]
\label{prop:pat_pointwise}
Let Assumption~\ref{ass:pat_B} hold, $\delta,\mu>0$ and
$\Theta\in(0,\infty)^4$. Then $D_g(x,y)\leq D_{h_y}(x,y)$ for all $x,y\in C$, i.e., $g$ is uniformly
$1$-smooth relative to $(h_y)_{y\in C}$.
\end{proposition}
The proof is given in Appendix~\ref{app:proof:prop:pat_pointwise}.

\subsection{Update step and convergence}

At $x^k=(w^k,z^k)$, the weights $a_i^k:=a_i(w^k)$ and the anchor in
$Q_{\Theta,x^k}$ from \eqref{eq:pat_Q_split} are fixed during the inner solve and all backtracking
trials. For $f$ and $g$ from \eqref{eq:pat_openC} and the kernel
$h_{x^k}$ from \eqref{eq:pat_h_adaptive}, multiplying the objective of
$T_{\tau_k}(x^k)$ in \eqref{D:OperT} by $\tau_k$ and dropping constants, the update involves
\begin{equation}\label{eq:pat_Qprox}
\min_{w>0,\ z\in[0,1]^N}\
-\sum_{i=1}^N a_i^k\log w_i+\frac\mu2\norm{w}^2+Q_{\Theta,x^k}(w,z)
+R_{\mathrm{AT}}(z)+\ang{p^k}{w}+\ang{q^k}{z},
\end{equation}
with $p^k=\tau_k\nabla_wg(x^k)+a^k/w^k-\mu w^k$ and
$q^k=\tau_k\nabla_zg(x^k)-\nabla R_{\mathrm{AT}}(z^k)$. This problem is
strongly convex with a unique minimizer, and the logarithm keeps the image
positive. Since $Q_{\Theta,x^k}$ has no cross terms, it splits into an
image and an edge problem, which we solve by diagonally scaled proximal
gradient with backtracking until a KKT tolerance or an iteration cap is
reached. These inexact updates are not covered by our analysis and are left for future work. To apply the convergence theory of Section~\ref{sec:bregman_framework},
the next proposition verifies its standing assumptions for the Poisson--AT
model.

\begin{proposition}[Verification for the Poisson--AT model]
\label{prop:pat_assumptions}
Let Assumption~\ref{ass:pat_B} hold, $\lambda,\gamma,\varepsilon,\delta,\mu>0$
and $\Theta\in(0,\infty)^4$. Then $f$, $g$ and $(h_y)_{y\in C}$ satisfy
Assumptions~\ref{A:AssumptionA}, \ref{A:AssumptionB} and~\ref{A:AssumptionC}, and
$\widehat\Psi=\Psi$ has the KL property on its domain.
\end{proposition}
The proof is given in Appendix~\ref{app:proof:prop:pat_assumptions}.

Since $G$ contains logarithms, $\Psi$ is not semialgebraic, and
since $G(w)=+\infty$ whenever $(Bw)_\ell=0$ for some $\ell$ with
$Y_\ell>0$, $\dom\Psi$ is not closed. Hence the KL result of \cite{BDL06}
for subanalytic functions that are continuous on a closed domain does not
apply directly. As the KL property is local, the proof of
Proposition~\ref{prop:pat_assumptions} applies \cite{BDL06} on small closed balls around points of $\dom\Psi$. For a similar Kullback--Leibler model,
\cite[Proposition~4.3]{DVVC2026} instead extends \cite{BDL06} to
non-closed domains; this requires additional conditions such as
coercivity.

\subsection{Fixed-kernel Bregman proximal gradient}
\label{subsec:pat_fixed_bpg}

As a baseline, we use BPG \cite{BSTV18} with the anchor-independent kernel
\begin{equation}\label{eq:pat_hfix}
    h_{\mathrm{fix}}(w,z):=-\sum_{i=1}^N\overline a_i\log w_i
    +\frac\mu2\norm{w}^2
    +\sum_{j=1}^2\sum_{i=1}^N\Bigl(\frac{\theta^2}{3}(D_jw)_i^4
    +(D_jw)_i^2z_i^2+\frac{1}{3\theta^2}z_i^4\Bigr)
    +R_{\mathrm{AT}}(z).
\end{equation}
It is obtained from the adaptive kernel \eqref{eq:pat_h_adaptive} by
removing the dependence on the anchor: the weights $a_i(u)$ are replaced by
their anchor-independent upper bounds $\overline a_i$, and the coupling
kernel $Q_{\Theta,y}$ by a convex quartic that dominates the coupling
everywhere. Appendix~\ref{app:pat_fixed_bpg} shows that $g$ is $1$-smooth
relative to $h_{\mathrm{fix}}$ (Proposition~\ref{prop:pat_fixed_relative}). Since $h_{\mathrm{fix}}$ contains the
mixed terms $(D_jw)_i^2z_i^2$, its subproblem must be solved jointly in
$(w,z)$. We solve it by a diagonally scaled proximal gradient method with
backtracking.

% , using the logarithmic proximal map for $w$ and the projection
% onto $[0,1]^N$ for $z$, until a KKT tolerance or an iteration cap is
% reached; as for VBPG, these updates are inexact.

\section{Application to sparse nonnegative matrix factorization}
\label{sec:sparse_nmf}

Our second application has a coupling of rank $R\geq1$ and a nonconvex
nonsmooth term. Nonnegative matrix factorization approximates a nonnegative data matrix
$Y\in\R_+^{n_1\times n_2}\setminus\{0\}$ by a product $WZ^\top$ of two
nonnegative factors $W\in\R_+^{n_1\times R}$ and $Z\in\R_+^{n_2\times R}$ of
low rank $R$; the $\ell_0$ penalties make the factors sparse. We denote the
rows of $W$ and $Z$ by $w_i\in\R^R$ and $z_j\in\R^R$, so that
$(WZ^\top)_{ij}=\langle w_i,z_j\rangle$. To cast \eqref{eq:nmf_objective_intro} in the form $(\PPP)$ with
$x=(W,Z)$ and $C=\overline C=\R^{n_1\times R}\times\R^{n_2\times R}$, we
take the data fit as the smooth part and all other terms as the
nonsmooth part:
\begin{equation}\label{eq:nmf_problem}
\begin{aligned}
    g(W,Z)&:=\tfrac12\norm{Y-WZ^\top}_F^2,\\
    f(W,Z)&:=\beta_W\norm{W}_0+\beta_Z\norm{Z}_0
    +\tfrac\mu2\bigl(\norm{W}_F^2+\norm{Z}_F^2\bigr)
    +\delta_{\R_+^{n_1\times R}}(W)+\delta_{\R_+^{n_2\times R}}(Z).
\end{aligned}
\end{equation}
The term with $\mu>0$ removes the scaling invariance
$(W,Z)\mapsto(cW,c^{-1}Z)$ and makes $\Psi=f+g$ coercive; $f$ is
nonconvex because of the $\ell_0$ penalties. Expanding the data fit term gives
\[
    g(W,Z)=\tfrac12\norm{Y}_F^2-\ang{Y}{WZ^\top}+\tfrac12C_{\mathrm{bl}}(W,Z),
    \qquad
    C_{\mathrm{bl}}(W,Z)=\sum_{i=1}^{n_1}\sum_{j=1}^{n_2}\langle w_i,z_j\rangle^2,
\]
which is the squared bilinear coupling \eqref{eq:bilin_C} with one term for
each pair $k=(i,j)$ and $A_kW=w_i$, $B_kZ=z_j$.

\subsection{An anchor-dependent kernel and the update step}
\label{subsec:nmf_kernel}

For an anchor $y=(U,V)$ with rows $u_i,v_j$, let $S=W-U$, $T=Z-V$ with
rows $s_i,t_j$. Using
$\sum_{i,j}\langle v_j,s_i\rangle^2=\norm{SV^\top}_F^2$, the kernel
\eqref{eq:bilin_Q} becomes
\begin{equation}\label{eq:nmf_Q}
\begin{aligned}
    Q^{\mathrm{bl}}_{\Theta,y}(W,Z)
    &=(1+\alpha)(1+\varrho)\norm{SV^\top}_F^2
      +\varrho'\norm{V}_F^2\norm{S}_F^2
      +\kappa\theta^2n_2\textstyle\sum_{i}\norm{s_i}^4\\
    &\quad+(1+\alpha)(1+\varrho^{-1})\norm{UT^\top}_F^2
      +\varrho'^{-1}\norm{U}_F^2\norm{T}_F^2
      +\kappa\theta^{-2}n_1\textstyle\sum_{j}\norm{t_j}^4 .
\end{aligned}
\end{equation}
The bilinear term has a $\norm{Y}_2$-Lipschitz gradient, so we define
\begin{equation}\label{eq:nmf_h}
    h_y(W,Z):=\frac12\norm{Y}_2\bigl(\norm{W}_F^2+\norm{Z}_F^2\bigr)
    +\frac12Q^{\mathrm{bl}}_{\Theta,y}(W,Z).
\end{equation}

\begin{proposition}[Uniform upper bound for NMF]
\label{prop:nmf_upper}
For $\Theta\in(0,\infty)^4$, $g$ is uniformly $1$-smooth relative to
$(h_y)_{y\in C}$.
\end{proposition}
The proof is given in Appendix~\ref{app:proof:prop:nmf_upper}.

Since \eqref{eq:nmf_Q} has no cross terms between $S$ and $T$, and
$\norm{SV^\top}_F^2=\sum_is_i^\top V^\top Vs_i$, the update
\begin{equation}\label{eq:nmf_subproblem}
    x^{k+1}\in\argmin_{x}
    \Bigl\{f(x)+\ang{\grad g(x^k)}{x-x^k}+\tfrac1{\tau_k}D_{h_{x^k}}(x,x^k)\Bigr\}
\end{equation}
at the anchor $x^k=(U,V)$, with rows $u_i$ of $U$ and $v_j$ of $V$, splits
into $n_1+n_2$ independent problems in $\R^R$, one for each row of $W$ and
of $Z$. Since both blocks are linearized at the same anchor,
the update changes $W$ and $Z$ simultaneously and is not an alternating
scheme. We solve each row problem approximately by iterative hard
thresholding (IHT) with backtracking \cite{BD08,ABS13}.

% The problem for the $i$-th row of $W$ reads
% \begin{equation}\label{eq:nmf_row}
%     \min_{w\in\R^R_+}\ \ang{p_i}{w-u_i}+\tfrac12(w-u_i)^\top M_W(w-u_i)
%       +\tfrac{a_W}2\norm{w-u_i}^4+\beta_W\norm{w}_0,
% \end{equation}
% where the linear term comes from $\nabla g$ and the $\mu$-term, the
% quadratic and quartic terms from $\tau_k^{-1}D_{h_{x^k}}$, and
% \[
% \begin{aligned}
%     &p_i:=\bigl[(UV^\top-Y)V+\mu U\bigr]_{i,:},\qquad
%     a_W:=\tfrac{\kappa\theta^2n_2}{\tau_k},\\
%     &M_W:=\tfrac1{\tau_k}\bigl[(1+\alpha)(1+\varrho)V^\top V
%     +(\varrho'\norm{V}_F^2+\norm{Y}_2)I_R\bigr]+\mu I_R .
% \end{aligned}
% \]
% The problems for the rows of $Z$ are obtained similarly. 

\subsection{Convergence and fixed-kernel baseline}
\label{subsec:nmf_fixed_bpg}

\begin{proposition}[Verification and convergence for NMF]
\label{prop:nmf_assumptions}
Let $\mu>0$, $\beta_W,\beta_Z\geq0$ and $\Theta\in(0,\infty)^4$. Then
Assumptions~\ref{A:AssumptionA}, \ref{A:AssumptionB} and~\ref{A:AssumptionC} hold with $L=1$, and
$\Psi$ is a KL function. If $(x^k)_{k\in\nn}$ is generated by
Algorithm~\ref{alg:variable_bpg_backtracking} with exact updates
\eqref{eq:nmf_subproblem}, it has finite length and converges to a
critical point of $\Psi$.
\end{proposition}
The proof is given in Appendix~\ref{app:proof:prop:nmf_assumptions}.

% No condition
% on the cluster points is needed, since $h_y$ has no barrier. For $\beta_W,\beta_Z>0$, $x$ is critical if and only if $x\geq0$
% and $\nabla g(x)+\mu x$ vanishes on the support of $x$.
As a baseline, BPG uses the anchor-independent kernel
\begin{equation}\label{eq:nmf_fixed_kernel}
    h_{\mathrm{fix}}(W,Z):=\tfrac34\,\pi_{\theta_1}(W,Z)^2
    +\tfrac12\norm{Y}_2\,\pi_{\theta_2}(W,Z),
    \qquad
    \pi_\theta(W,Z):=\theta\norm{W}_F^2+\theta^{-1}\norm{Z}_F^2,
\end{equation}
which for $\theta_1=\theta_2=1$ has the form of the kernels of
\cite{MO2019a}, and relative to which $g$ is $1$-smooth
(Proposition~\ref{prop:nmf_fixed_relative}). Its subproblem does not
split, since $\pi_{\theta_1}^2$ couples all entries; we solve it
approximately by IHT with backtracking.

\section{Experiments}
\label{sec:experiments}

We test whether the kernels of Sections~\ref{sec:poisson_at}
and~\ref{sec:sparse_nmf} reduce the objective faster than a fixed kernel and
alternating methods. We compare VBPG-WB, VBPG and BPG with the alternating methods BPALM,
A-BPALM \cite{AHGP2021}  (BPALM with backtracking), BMME \cite{HPGAP2022} and TITAN \cite{HPG2023},
and on NMF also with PALM \cite{BST14}, which does not apply to
Poisson--AT because $\nabla G$ is not Lipschitz continuous. Details of the baselines are
given in Appendix~\ref{app:baselines}.

\subsection{Poisson deblurring}
\label{subsec:v2_setting}

\paragraph{Setting.}
We use a synthetic phantom $w^\dagger$ with intensities in $[0,1]$ at
resolution $128\times128$, $B=EA$ with periodic $9\times9$ Gaussian blur
$A$ (standard deviation $1.5$ pixels), and exposures
$E\in\{50,500,5000\}$ (strong to weak noise); the counts
$Y_\ell\sim\operatorname{Poisson}((Bw^\dagger)_\ell)$ are drawn with
seed~0. We use $\theta=1$, $\alpha=\varrho=\varrho'=1$, $\mu=10^{-3}$,
$\delta=10^{-6}$, $\gamma=0.005$ and $\varepsilon=0.2$. VBPG-WB uses
$L_{\mathrm{init}}=0.1$, $\eta=2$ and $\epsilon=10^{-5}$; VBPG and BPG use
$L=1$ and $\tau=(1+10^{-5})^{-1}$. Inner solves stop at KKT
tolerance $10^{-4}$ or after $100$ iterations. The alternating methods update $w$ and then $z$ with closed-form block
steps: a Bregman step in $w$ and a quadratic step in $z$
(Appendix~\ref{app:alternating}). The analysis of TITAN \cite[Section~4.3]{HPG2023}
assumes a kernel that is strongly convex on the whole space, which Burg's
entropy is not, so TITAN is run as a heuristic. For BMME, the
subsequential convergence result \cite[Theorem~4.1]{HPGAP2022} applies
under the same boundedness and interiority conditions as
Theorem~\ref{thm:variable_bregman_convergence}, but the global convergence
result \cite[Theorem~4.2]{HPGAP2022} requires $\nabla g$ and the gradients
of the kernels to be Lipschitz continuous on bounded sets, which fails for
$G$ and Burg's entropy near the boundary of $[0,\infty)^N$. All methods start from
$w_i^0=\max\{Y_i/E,1\}$ and $z^0=\1$ and run for $1000$ outer iterations.
We tune $\lambda$ over the grids
$\{0.001,\dots,0.005\}$ ($E=50$), $\{0.0005,0.001,0.002,0.004,0.008\}$
($E=500$) and $\{0.0001\cdot2^j:j=0,\dots,5\}$ ($E=5000$), and select
the value with the highest PSNR (bold entries in the full grids of
Appendix~\ref{subsec:v2_optimal_params}). As a
reference we solve the convex Poisson--TV problem \cite{ROF92,ZBZB09}
\begin{equation}\label{eq:v2_tv}
    \min_{0\leq w\leq 1}\;
    \lambda\sum_{\ell=1}^M\mathcal D_{\mathrm{KL}}\bigl(Y_\ell,(Bw)_\ell\bigr)
    +\alpha\sum_{i=1}^N\sqrt{(D_1w)_i^2+(D_2w)_i^2}
\end{equation}
by a preconditioned primal--dual method \cite{CP11} (relative gap
$10^{-4}$ or $30\,000$ iterations) with $\lambda=0.25/E$ and
$\alpha/\lambda\in\{4,8,16,32,64\}$.

\begin{table}[htbp]
\centering
\caption{Best PSNR (dB) over the parameter grids after $1000$ outer
iterations (Poisson--TV: at convergence or after $30\,000$ iterations);
best value per row in bold.}
\label{tab:v2_best_psnr}
\setlength{\tabcolsep}{4pt}
\begin{tabular}{rrrrrrrrr}
\toprule
$E$ & VBPG-WB & VBPG & BPG & BPALM & A-BPALM & BMME & TITAN & Poisson--TV\\
\midrule
50   & \textbf{29.15} & \textbf{29.15} & 28.37 & 28.11 & 28.44 & 25.74 & 25.50 & 28.87\\
500  & \textbf{32.26} & 32.18 & 29.83 & 29.74 & 30.83 & 29.74 & 28.27 & 31.94\\
5000 & \textbf{39.58} & 39.52 & 29.92 & 29.93 & 35.37 & 31.04 & 28.65 & 34.43\\
\bottomrule
\end{tabular}
\end{table}

\begin{table}[htbp]
\centering
\caption{Final objective values at the $\lambda$ that maximizes the
PSNR of VBPG-WB; lowest value per row in bold.}
\label{tab:v2_objectives}
\setlength{\tabcolsep}{4pt}
\begin{tabular}{rrrrrrrrr}
\toprule
$E$ & $\lambda$ & VBPG-WB & VBPG & BPG & BPALM & A-BPALM & BMME & TITAN\\
\midrule
50   & $0.003$  & 30.4379 & \textbf{30.4349} & 31.4336 & 31.8516 & 30.6296 & 30.8587 & 31.4052\\
500  & $0.001$  & \textbf{13.3564} & 13.3620 & 14.6595 & 14.9162 & 13.5588 & 14.1945 & 14.9177\\
5000 & $0.0016$ & \textbf{17.5275} & 17.5329 & 26.4570 & 26.5255 & 17.7193 & 21.0037 & 26.4933\\
\bottomrule
\end{tabular}
\end{table}

\paragraph{Results.}
VBPG-WB and VBPG reach nearly the same reconstructions and nearly identical, lowest final objectives
(Tables~\ref{tab:v2_best_psnr} and~\ref{tab:v2_objectives}). BPG ends at a clearly higher objective, with a
gap that grows as the noise decreases, consistent with its lower PSNR.
All alternating methods end at higher objectives and lower PSNR. BPALM almost behaves like BPG. A-BPALM is the best
alternating method. TITAN ends close to BPALM and BPG. The best
Poisson--AT reconstruction is ahead of Poisson--TV by $0.28$, $0.32$ and
$5.15$~dB at $E=50$, $500$ and $5000$.

\begin{figure}[!t]
\centering
\includegraphics[width=0.325\linewidth]{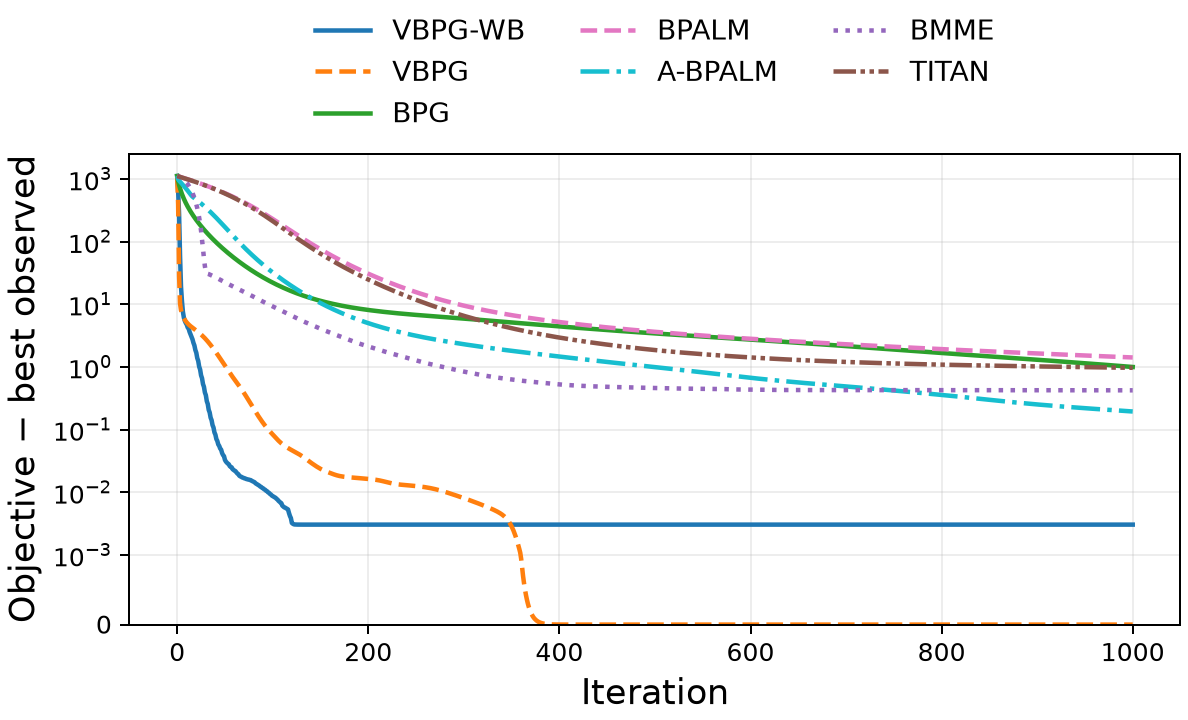}\hfill
\includegraphics[width=0.325\linewidth]{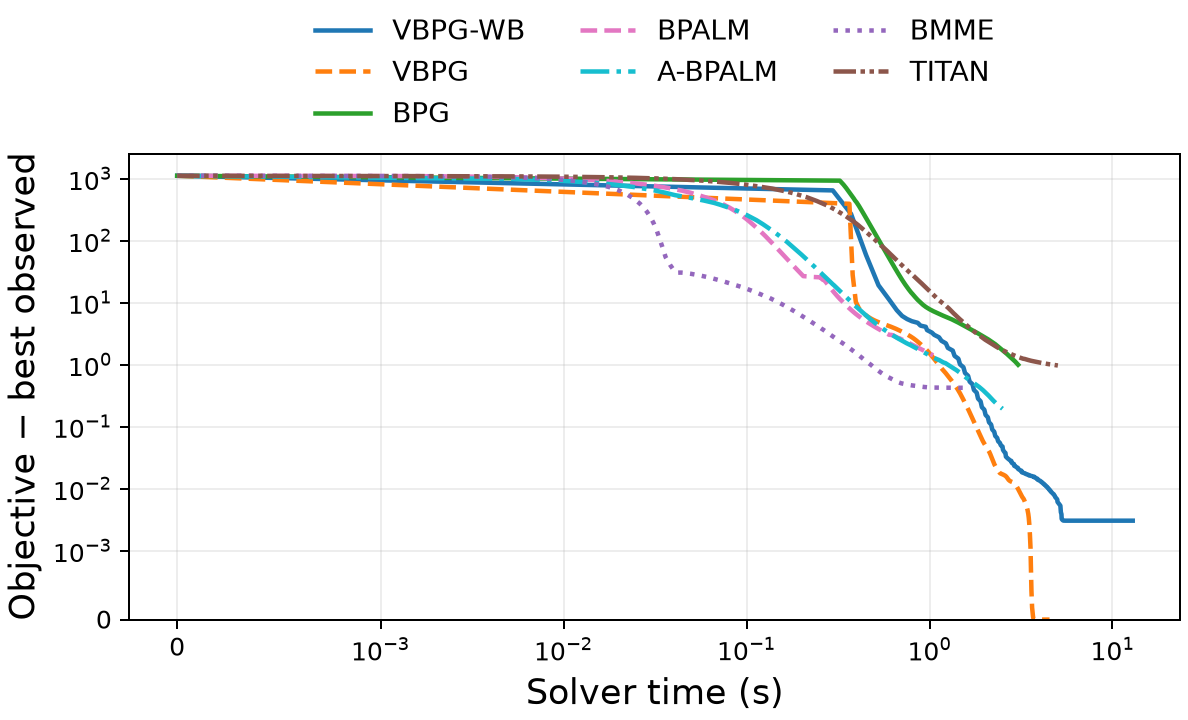}\hfill
\includegraphics[width=0.325\linewidth]{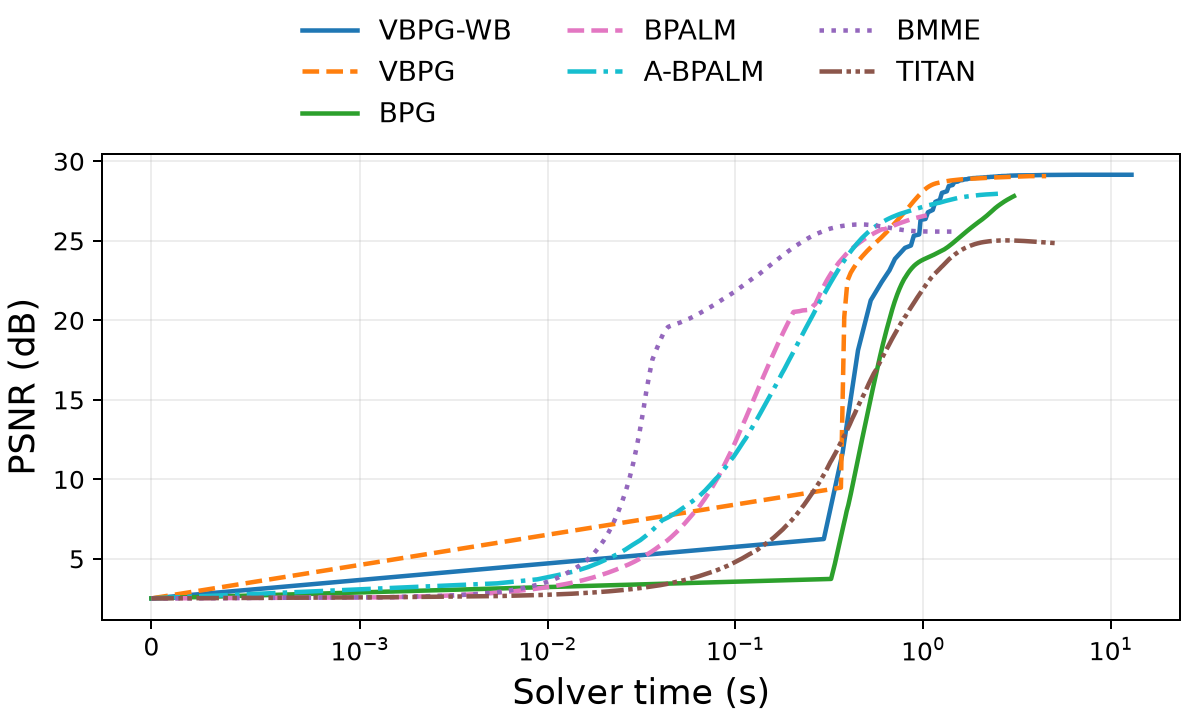}
\caption{Convergence histories at $128\times128$, $E=50$,
$\lambda=0.003$. From left to right, the panels show the objective gap
against outer iteration, the objective gap against solver time, and
PSNR against solver time.}
\label{fig:v2_conv_128_E50}
\end{figure}

\begin{figure}[!t]
\centering
\includegraphics[width=0.325\linewidth]{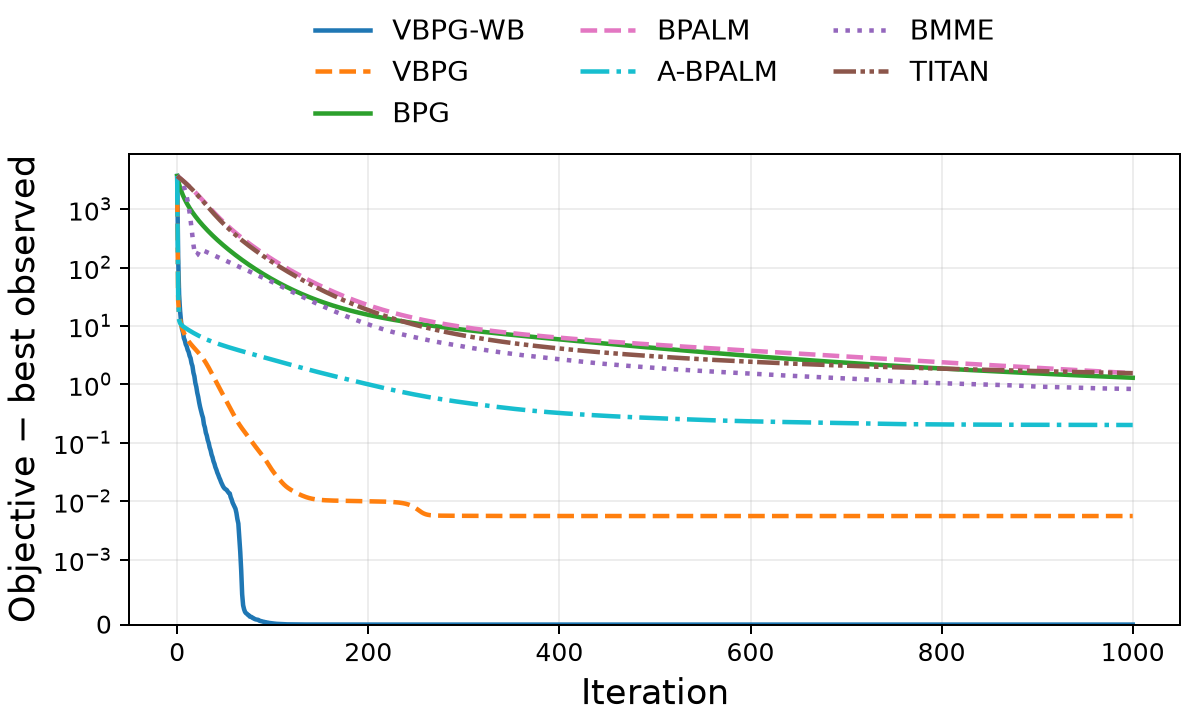}\hfill
\includegraphics[width=0.325\linewidth]{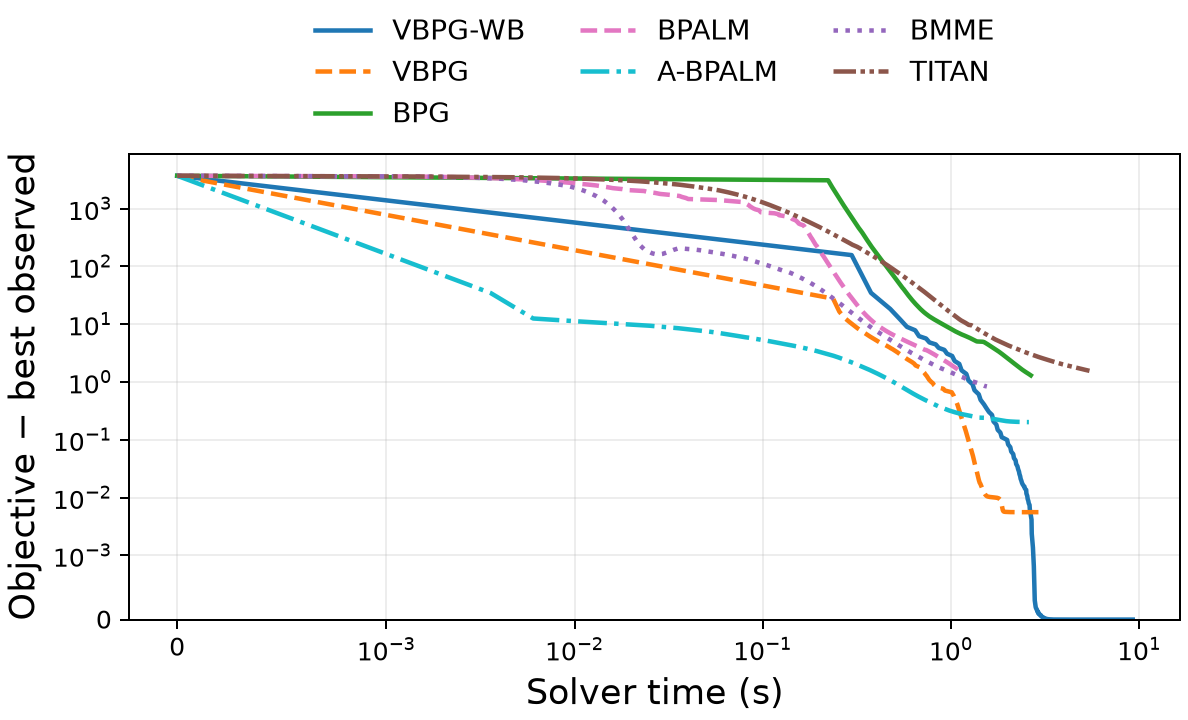}\hfill
\includegraphics[width=0.325\linewidth]{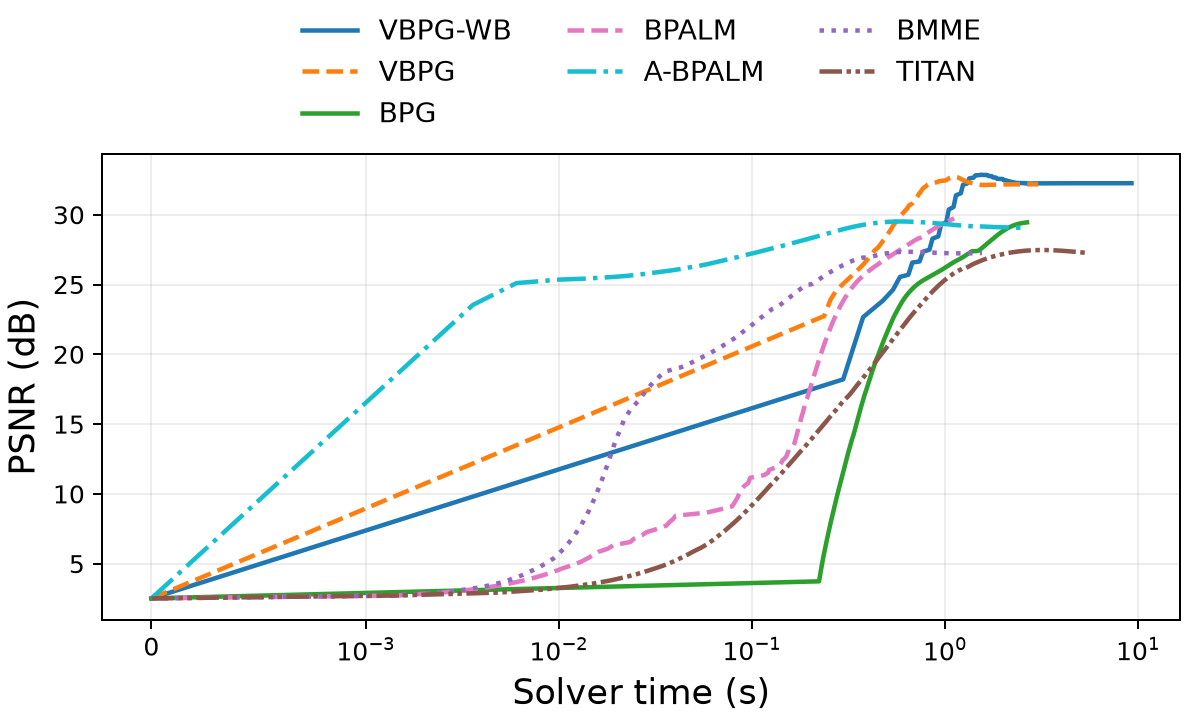}
\caption{Convergence histories at $128\times128$, $E=500$,
$\lambda=0.001$. Panels as in Figure~\ref{fig:v2_conv_128_E50}.}
\label{fig:v2_conv_128_E500}
\end{figure}

\begin{figure}[!t]
\centering
\includegraphics[width=0.325\linewidth]{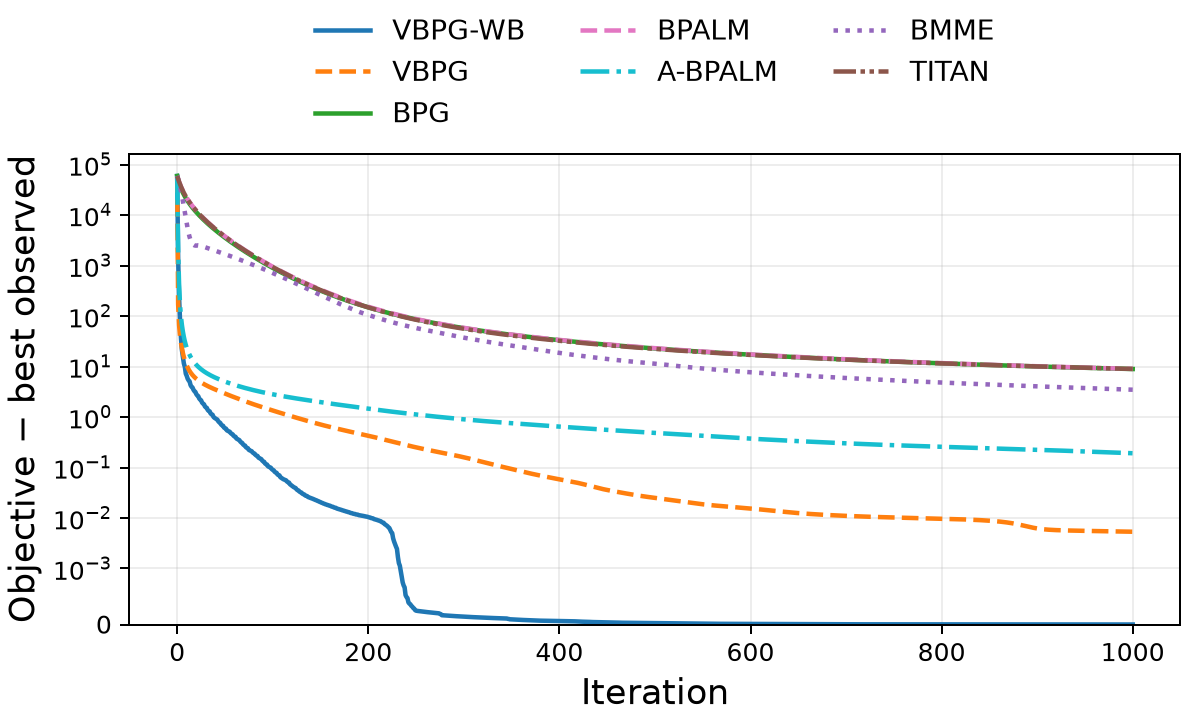}\hfill
\includegraphics[width=0.325\linewidth]{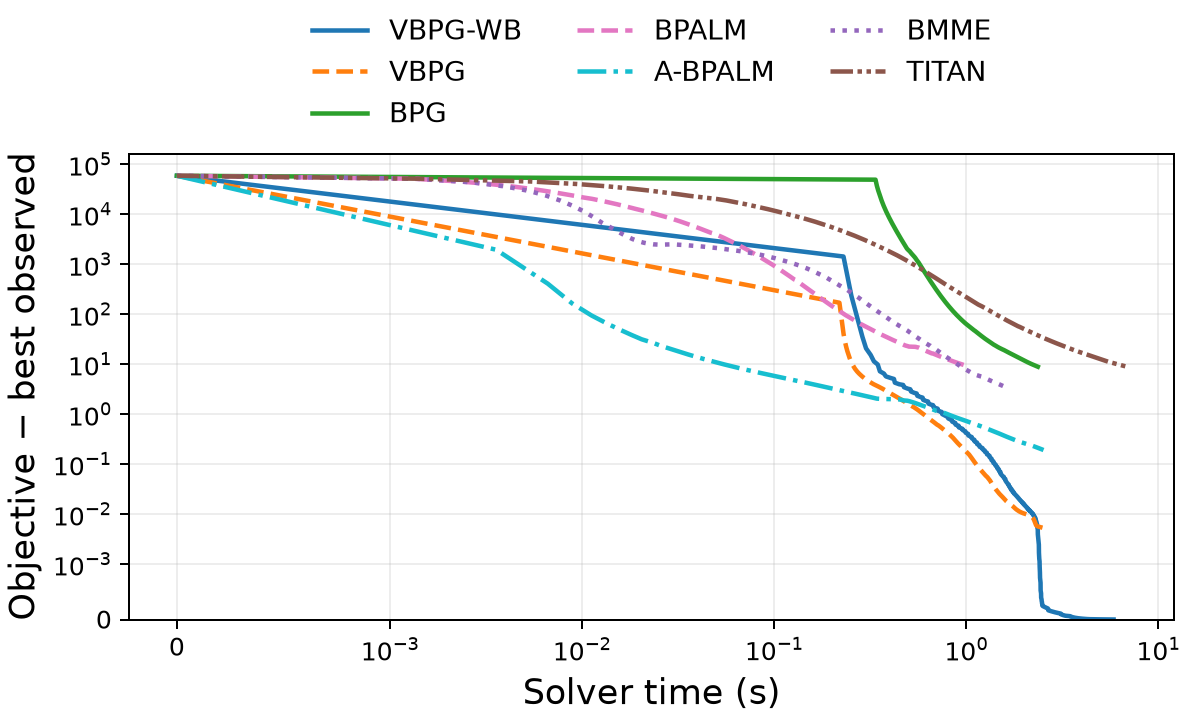}\hfill
\includegraphics[width=0.325\linewidth]{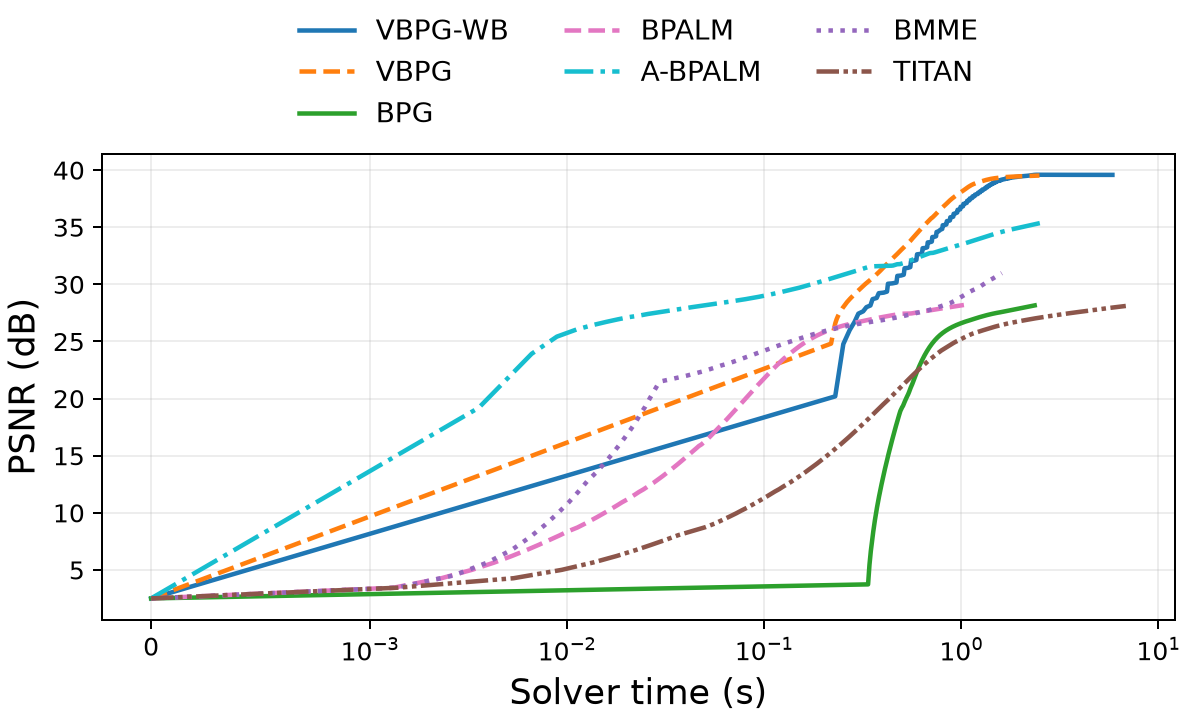}
\caption{Convergence histories at $128\times128$, $E=5000$,
$\lambda=0.0016$. Panels as in Figure~\ref{fig:v2_conv_128_E50}.}
\label{fig:v2_conv_128_E5000}
\end{figure}

Figures~\ref{fig:v2_conv_128_E50}--\ref{fig:v2_conv_128_E5000} show
the convergence histories at the $\lambda$ of
Table~\ref{tab:v2_objectives}; the objective gap is measured against the
lowest objective value that any solver attains within $10\,000$
iterations. VBPG-WB and VBPG decrease the objective much faster per
iteration than all other methods; VBPG-WB is more expensive per
iteration than VBPG because of its trial steps. The alternating methods
have closed-form block steps and are cheapest per iteration. They lead initially but VBPG and
VBPG-WB overtake them eventually.


\FloatBarrier
\subsection{$\ell_0$-regularized nonnegative matrix factorization}
\label{subsec:nmf_experiments}

\paragraph{Setting.}
We use synthetic data of sizes $100\times80$ ($R=5$), $300\times200$
($R=10$) and $1000\times500$ ($R=20$). The ground-truth factors have
entries uniform in $[0,1]$, set to zero with probability $0.7$ ($0.8$
for the largest size), and $Y=\max\{W^\star Z^{\star\top}+N,0\}$ (entrywise), where the entries
of $N$ are independent Gaussian with mean zero and standard deviation
$0.05\,s$, and $s$ is the standard deviation of the entries of
$W^\star Z^{\star\top}$. We set
$\beta_W=\beta_Z=10^{-3}\norm{Y}_F^2/((n_1+n_2)R)$ and $\mu=10^{-3}$.
VBPG-WB and VBPG use $\Theta=(1,1,1,1)$, BPG uses $\theta_1=\theta_2=1$,
VBPG and BPG use $\tau=(1+10^{-5})^{-1}$, and VBPG-WB uses
$L_{\mathrm{init}}=10^{-2}$, $\eta=2$, $\epsilon=10^{-5}$. Every
subproblem is solved by IHT with backtracking (relative change $10^{-6}$
or $50$ steps),
row-wise for VBPG-WB and VBPG and jointly for BPG. PALM uses the block
Lipschitz constants $\norm{Z^\top Z}_2+\mu$ and $\norm{W^\top W}_2+\mu$;
BPALM and A-BPALM use the product kernel of \cite{AHGP2021}.
A-BPALM estimates the block constants by backtracking as for
Poisson--AT. BMME and TITAN add extrapolation to the steps of PALM (BMME
is a heuristic here, as the $\ell_0$ penalty has no convex surrogate).
All methods start from the same random positive point and run $1000$
iterations; the objective gap is measured against the lowest objective
value that any solver attains within $10\,000$ iterations.

\begin{figure}[!htb]
\centering
\includegraphics[width=0.325\linewidth]{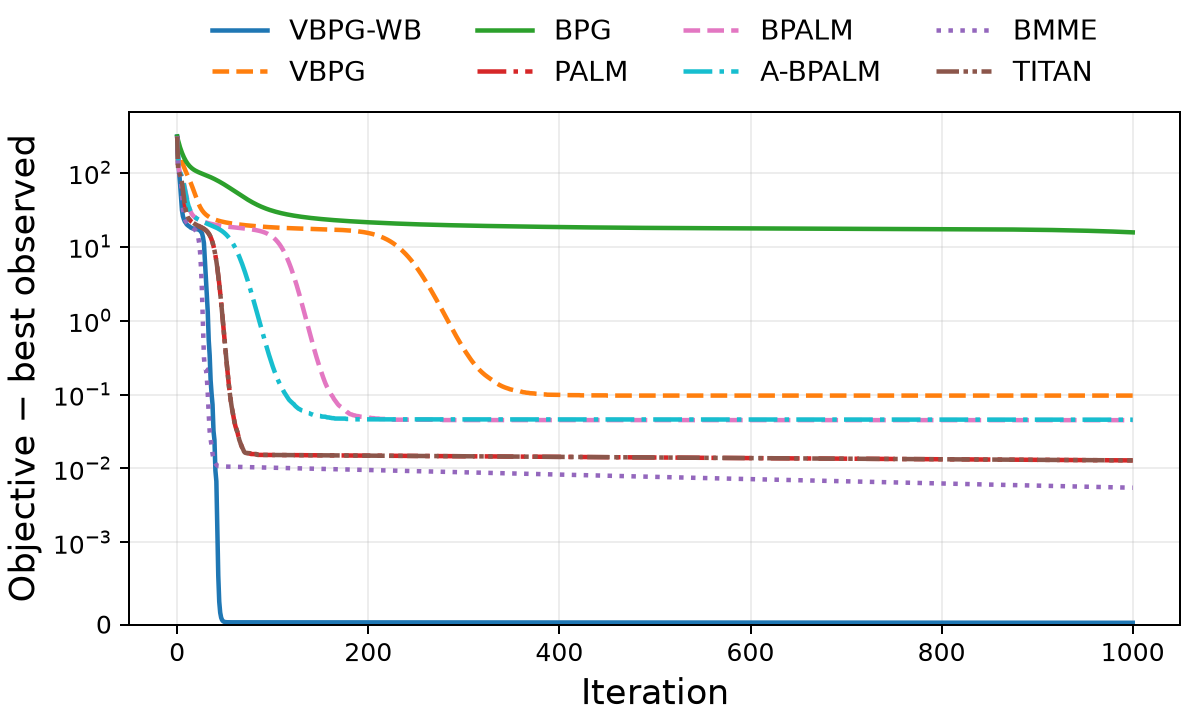}\hfill
\includegraphics[width=0.325\linewidth]{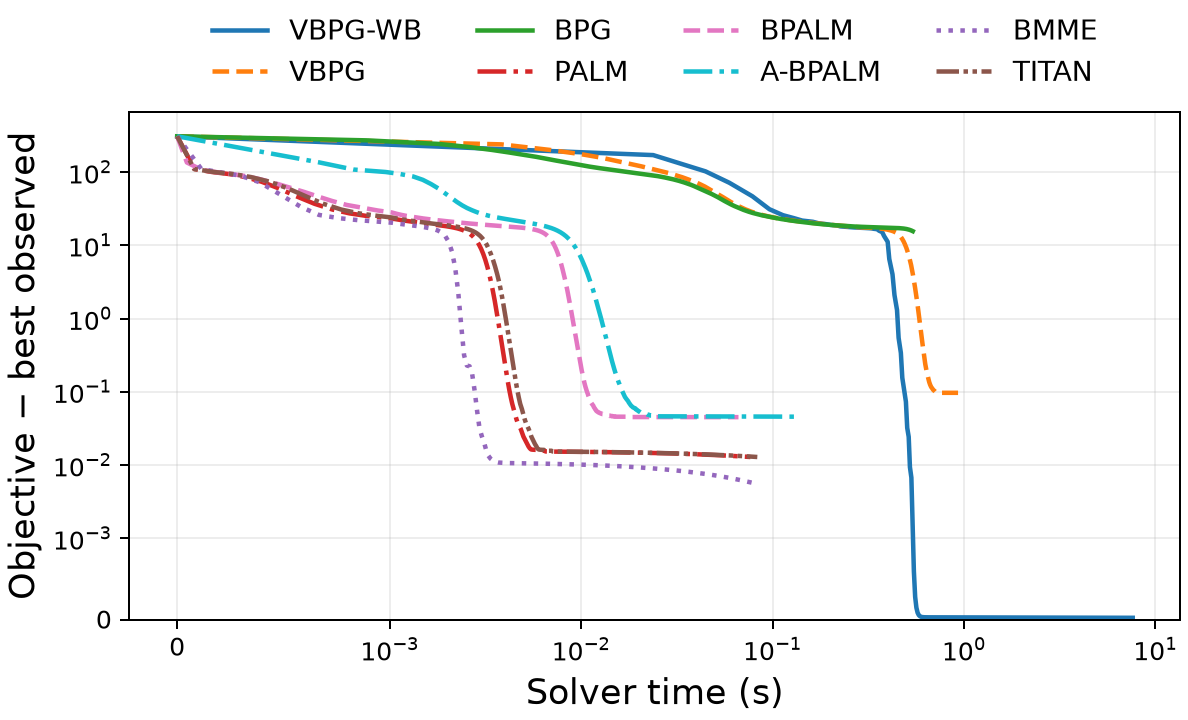}\hfill
\includegraphics[width=0.325\linewidth]{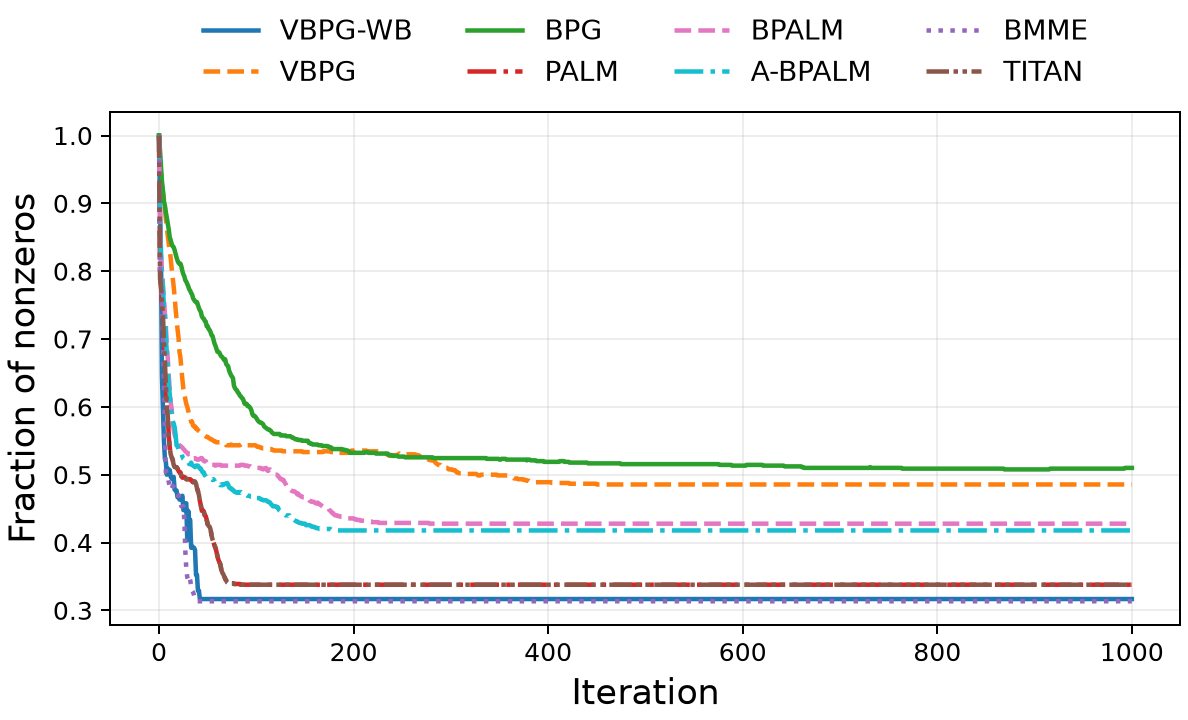}
\caption{$\ell_0$-regularized NMF, $Y\in\R^{100\times80}$, rank $R=5$.
From left to right, the panels show the objective gap against outer
iteration, the objective gap against solver time, and the fraction of
nonzero entries of $(W^k,Z^k)$ against outer iteration.}
\label{fig:nmf_small}
\end{figure}

\begin{figure}[!htb]
\centering
\includegraphics[width=0.325\linewidth]{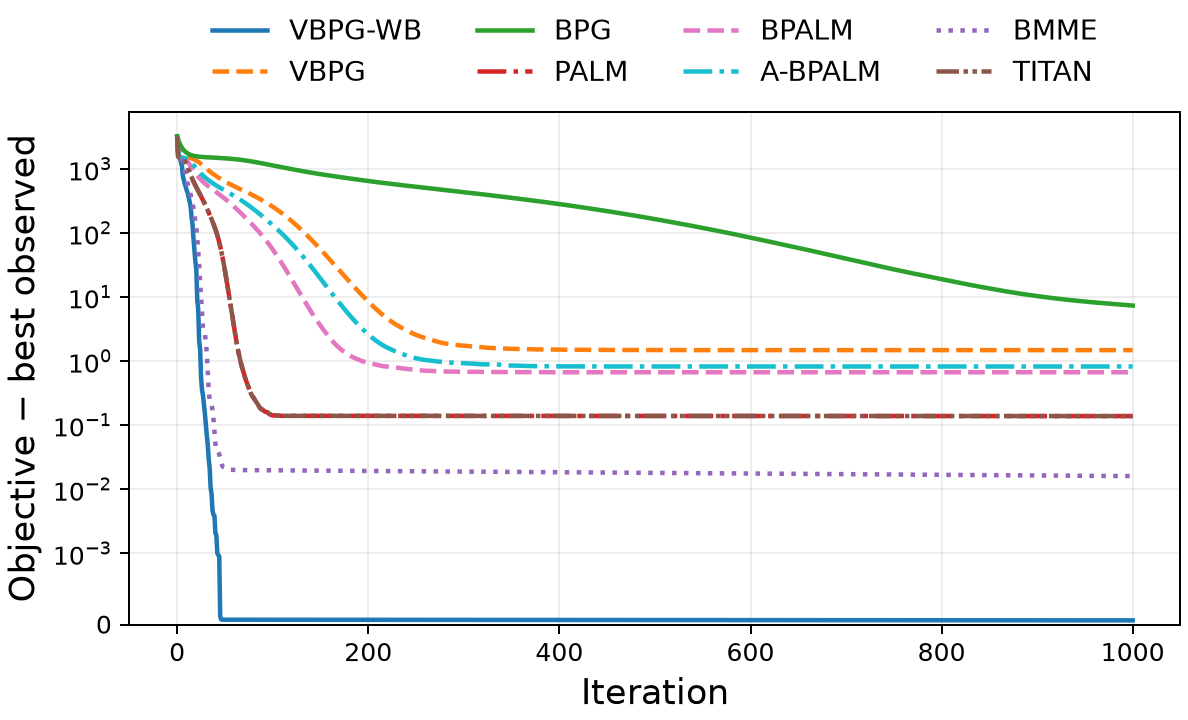}\hfill
\includegraphics[width=0.325\linewidth]{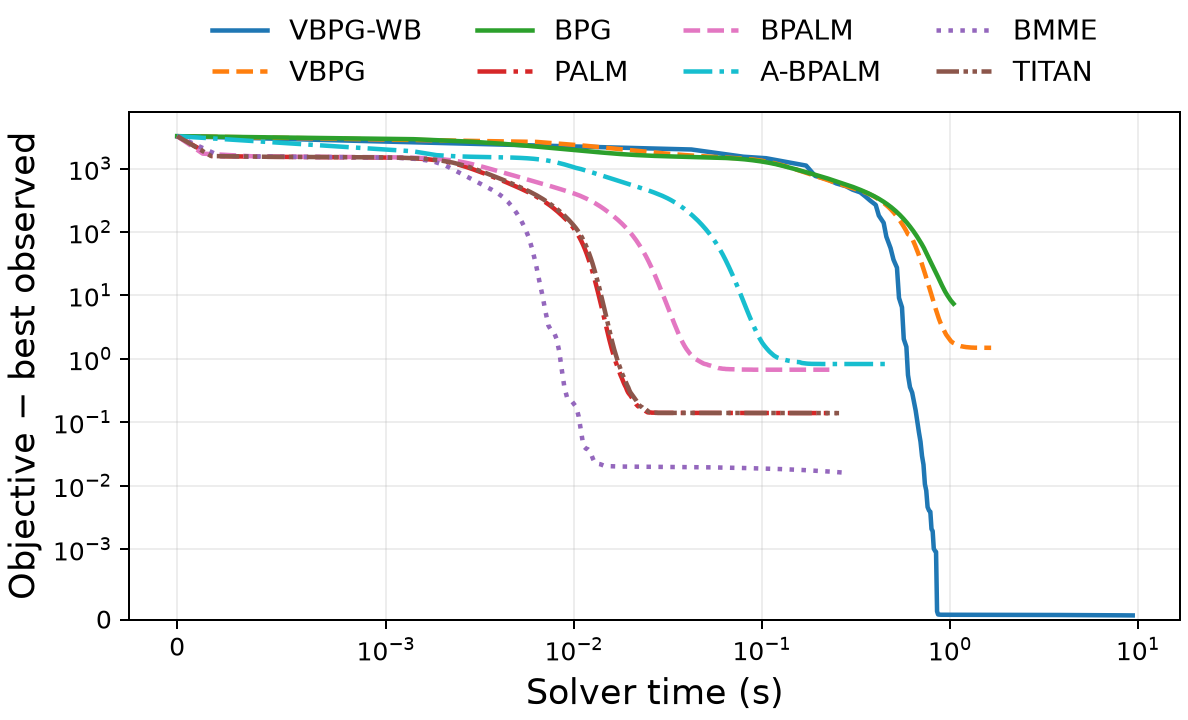}\hfill
\includegraphics[width=0.325\linewidth]{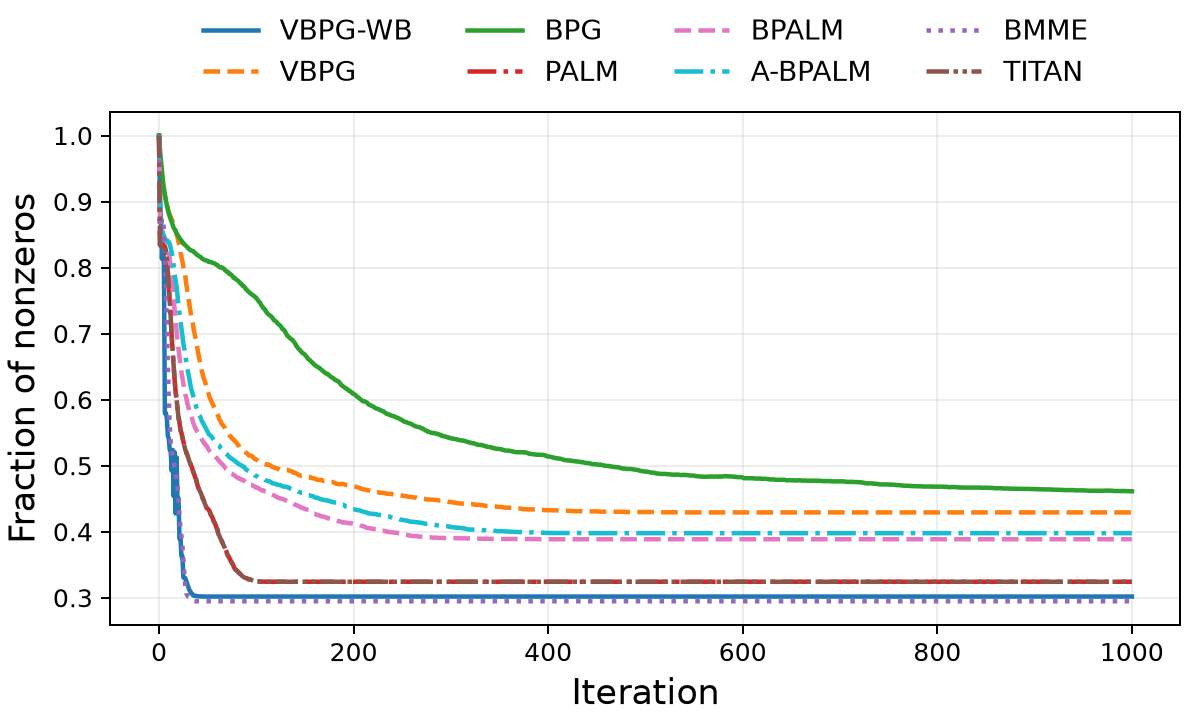}
\caption{$\ell_0$-regularized NMF, $Y\in\R^{300\times200}$, rank $R=10$.
Panels as in Figure~\ref{fig:nmf_small}.}
\label{fig:nmf_medium}
\end{figure}

\begin{figure}[!htb]
\centering
\includegraphics[width=0.325\linewidth]{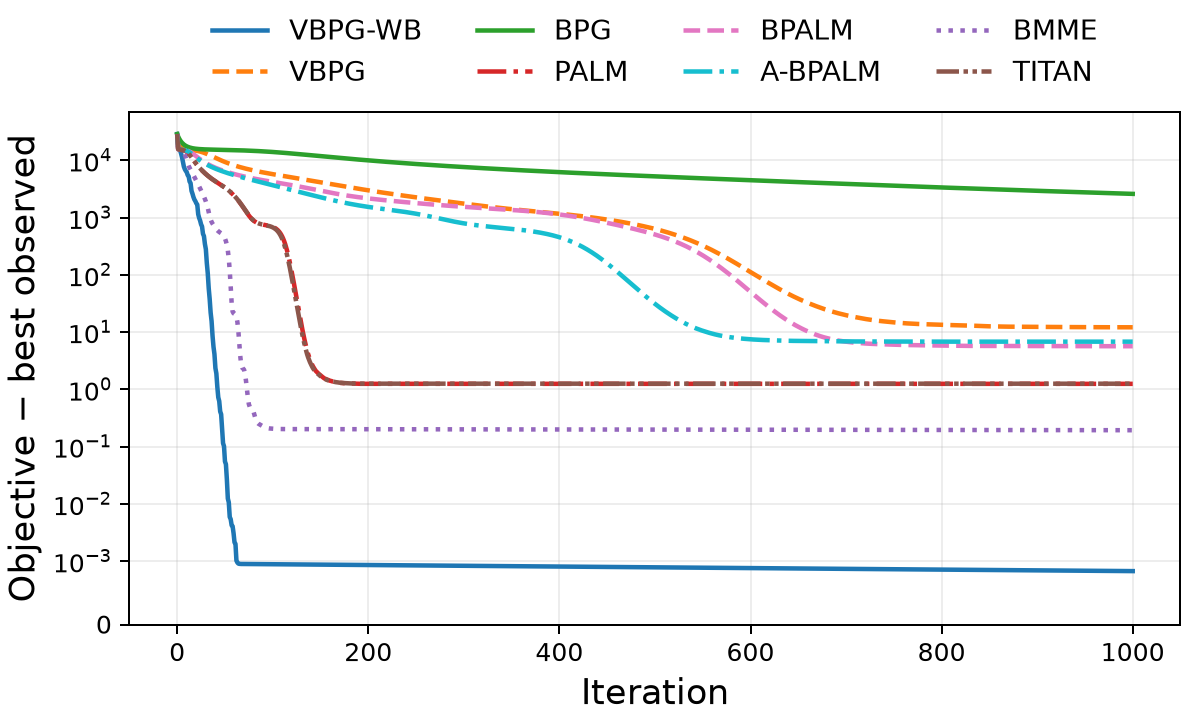}\hfill
\includegraphics[width=0.325\linewidth]{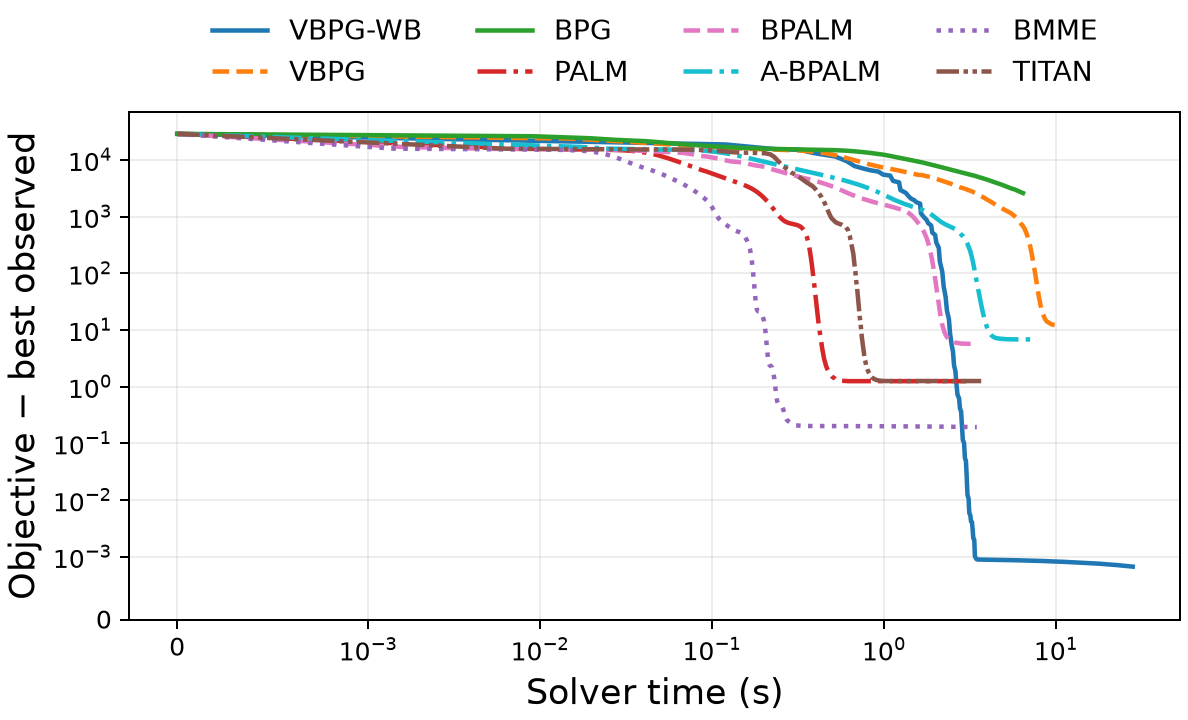}\hfill
\includegraphics[width=0.325\linewidth]{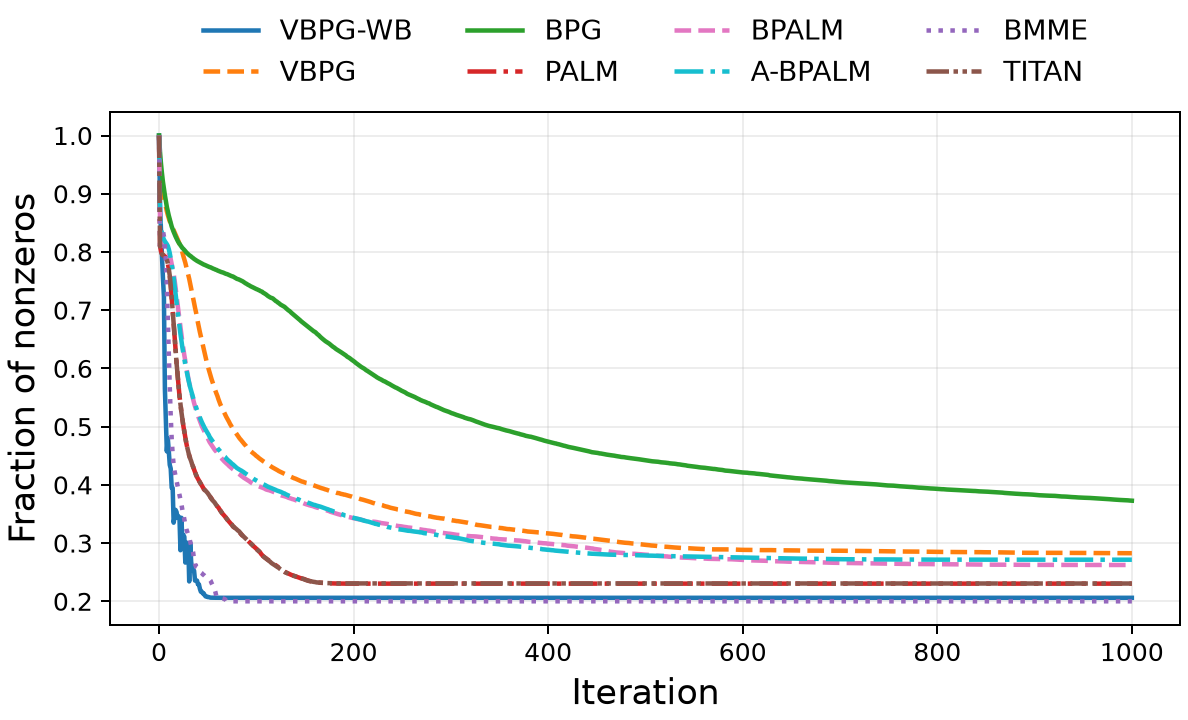}
\caption{$\ell_0$-regularized NMF, $Y\in\R^{1000\times500}$, rank $R=20$.
Panels as in Figure~\ref{fig:nmf_small}.}
\label{fig:nmf_large}
\end{figure}

\paragraph{Results.}
On all three sizes (Figures~\ref{fig:nmf_small}--\ref{fig:nmf_large}),
VBPG-WB attains the lowest objective.
The alternating methods are fastest in the first phase, but then
stagnate at higher values, and VBPG-WB overtakes them eventually. Among them, BMME attains the lowest objective, with slightly
sparser factors than VBPG-WB. TITAN essentially coincides
with PALM. BPALM progresses more slowly than PALM, and A-BPALM does not improve on it. VBPG is faster than
BPG, but both end above the alternating methods.


\section{Conclusion}

For squared bilinear couplings, we constructed novel anchor-dependent
kernels that majorize the coupling globally and are separable in the two
blocks, and applied them to the Poisson--AT model and to
$\ell_0$-regularized NMF. Since the kernel family fixes only the shape of
the kernels, their scale can be set as a step size (VBPG) or estimated by
backtracking (VBPG-WB). VBPG and VBPG-WB converge to critical points also for
nonconvex nonsmooth $f$. In our experiments, the variable-kernel methods
reached lower objective values than fixed-kernel BPG, and VBPG-WB also
lower than all alternating methods on both problems. For Poisson--AT, the variable-kernel methods
also gave clearly higher PSNR. Our guarantees assume exact updates,
whereas the experiments use inexact inner solvers; extending the analysis
to inexact updates, e.g., with the frameworks of \cite{Ochs16b,BOPR23}, and to inertial variants in the spirit of CoCaIn BPG
\cite{MOPS2020} is left for future work.

\section*{Acknowledgments}

This work was funded by the DFG (German Research Foundation) under grant DFG -- OC150/3-1. The authors used Artificial Intelligence assistants for brainstorming, literature search, deriving
theoretical results, writing and editing the manuscript, checking proofs,
calculations and numerical results, and implementing the experiments. The authors reviewed and verified all
content and take full responsibility for the paper.

{\small
\bibliographystyle{plain}
\bibliography{ochs}
}
\clearpage
\appendix
\section{Proofs}
\label{app:proofs}

\subsection{\texorpdfstring{Proof of Lemma~\ref{lem:relative_smoothness_equiv}}{Proof of Lemma}}
\label{app:proof:lem:relative_smoothness_equiv}
\begin{proof}
The linearization error of $Lh-g$ at $y$ is $LD_h(x,y)-D_g(x,y)$, and a
differentiable function on an open convex set is convex if and only if
its linearization error is nonnegative.
\end{proof}

\subsection{\texorpdfstring{Proof of Proposition~\ref{prop:uniform_upper_model}}{Proof of Proposition}}
\label{app:proof:prop:uniform_upper_model}
\begin{proof}
For $u\in C$, \eqref{eq:uniform_upper_model} is
\eqref{eq:uniform-relative-bound} with $(x,y)$ replaced by $(u,x)$, and for $u\notin\dom h_x$ the
right-hand side is $+\infty$. For $u\in(\barc\setminus C)\cap\dom h_x$,
let $u_t:=x+t(u-x)$ for $t\in[0,1)$. Then $u_t\in C$, since $C$ is open
and convex, so \eqref{eq:uniform_upper_model} holds at $u_t$:
$g(u_t)\leq g(x)+\langle\nabla g(x),u_t-x\rangle+LD_{h_x}(u_t,x)$. Convexity and lower semicontinuity of $h_x$ give
$h_x(u_t)\to h_x(u)$, and lower semicontinuity of $g$ gives
\eqref{eq:uniform_upper_model} as $t\to1$. The second claim follows by
adding $f(u)$ and using $L\leq1/\tau$.
\end{proof}

\subsection{\texorpdfstring{Proof of Proposition~\ref{prop:descent}}{Proof of Proposition}}
\label{app:proof:prop:descent}
\begin{proof}
(i) By Assumption~\ref{A:AssumptionB}(ii), every trial point lies in
$C$, so every trial scale $\zeta\geq L$ passes the test by
\eqref{eq:uniform-relative-bound}, and the $j$-th trial scale is
$L_{\mathrm{init}}\eta^j$, which gives the bound on the number of
increases. If an increase occurs, the rejected scale $L_k/\eta$ is
smaller than $L$, so $L_k<\eta L$.
(ii) Since $x^{k+1}$ minimizes the model in $T_{\tau_k}(x^k)$, comparing
with $u=x^k$ and adding the accepted test gives
$\Psi(x^{k+1})+(\tau_k^{-1}-L_k)D_{h_{x^k}}(x^{k+1},x^k)\leq\Psi(x^k)$,
and $\tau_k^{-1}-L_k=\epsilon$.
(iii) follows by summing (ii) and using $\Psi\geq v(\PPP)$, as in
\cite{BSTV18}.
\end{proof}

\subsection{\texorpdfstring{Proof of Theorem~\ref{thm:variable_bregman_convergence}}{Proof of Theorem}}
\label{app:proof:thm:variable_bregman_convergence}
\begin{proof}
The set $S:=\overline{\{x^k\}}$ is compact and contained in $C$, so
$B:=\operatorname{conv}S\subset C$ is compact and convex; let
$\sigma_B,M_B,L_{g,B}$ be the constants of
Assumption~\ref{A:AssumptionC}. On $C$,
$\widehat\Psi=\Psi$ and $\partial\widehat\Psi=\partial f+\nabla g$. We
verify (C1)--(C3) of \cite{BSTV18} for
$F:=\widehat\Psi$.

(C1) By Proposition~\ref{prop:descent} and
Assumption~\ref{A:AssumptionC}(i),
$\widehat\Psi(x^{k+1})\leq\widehat\Psi(x^k)-\rho_1\norm{x^{k+1}-x^k}^2$
with $\rho_1:=\epsilon\sigma_B/2$; in particular
$\norm{x^{k+1}-x^k}\to0$.

(C2) Since $x^{k+1}\in C$ is interior, the optimality condition of
\eqref{D:OperT} gives
$0\in\partial f(x^{k+1})+\nabla g(x^k)+\tau_k^{-1}(\nabla h_{x^k}(x^{k+1})-\nabla h_{x^k}(x^k))$,
so
\[
w^{k+1}:=\nabla g(x^{k+1})-\nabla g(x^k)-\tau_k^{-1}\bigl(\nabla h_{x^k}(x^{k+1})-\nabla h_{x^k}(x^k)\bigr)\in\partial\widehat\Psi(x^{k+1}).
\]
By Assumption~\ref{A:AssumptionC}(ii)--(iii) and
$\tau_k^{-1}\leq\widetilde L+\epsilon$
(Proposition~\ref{prop:descent}(i)),
$\norm{w^{k+1}}\leq\rho_2\norm{x^{k+1}-x^k}$ with
$\rho_2:=L_{g,B}+(\widetilde L+\epsilon)M_B$.

(C3) Let $x^{n_k}\to x^*\in B$; then also $x^{n_k+1}\to x^*$. Comparing
the minimizer $x^{n_k+1}$ of the model with $x^*$ and using
$D_{h_{x^{n_k}}}(x^*,x^{n_k})\leq\frac{M_B}{2}\norm{x^*-x^{n_k}}^2\to0$
gives
$\limsup_kf(x^{n_k+1})\leq f(x^*)$. With continuity of $g$ on $C$ and
lower semicontinuity of $\widehat\Psi$, the limit
$\ell=\lim\widehat\Psi(x^k)$ satisfies
$\ell\leq\widehat\Psi(x^*)\leq\ell$, so
$\widehat\Psi(x^{n_k})\to\widehat\Psi(x^*)$.

Thus $(x^k)_{k\in\nn}$ is a bounded gradient-like descent sequence for
$\widehat\Psi$. Parts (i) and (ii) follow from the abstract convergence
results for such sequences in \cite{BSTV18}, together with
$\omega(x^0)\subset C$ and $\partial\widehat\Psi=\partial\Psi$ on $C$.
\end{proof}

\subsection{\texorpdfstring{Proof of Corollary~\ref{cor:fixed_step_vbpg}}{Proof of Corollary}}
\label{app:proof:cor:fixed_step_vbpg}
\begin{proof}
With these parameters, the first trial of
Algorithm~\ref{alg:variable_bpg_backtracking} is drawn from $T_\tau(x^k)$
and passes the test by Assumption~\ref{A:AssumptionB}(iii). The claims
follow from Proposition~\ref{prop:descent} and
Theorem~\ref{thm:variable_bregman_convergence}.
\end{proof}

\subsection{\texorpdfstring{Proof of Proposition~\ref{prop:bilinear}}{Proof of Proposition}}
\label{app:proof:prop:bilinear}
\begin{proof}
Each summand of \eqref{eq:bilin_Q} is a nonnegative multiple of
$\langle c,\cdot\rangle^2$, $\norm{\cdot}^2$ or $\norm{\cdot}^4$ composed
with a linear map of $s$ or of $t$, hence convex, separable, and
homogeneous of degree two or four in $(s,t)$; so
$Q^{\mathrm{bl}}_{\Theta,y}$ and its gradient vanish at $y$, and
$D_{Q^{\mathrm{bl}}_{\Theta,y}}(\cdot,y)=Q^{\mathrm{bl}}_{\Theta,y}$.
Let $\hat u_k=A_ku$, $\hat v_k=B_kv$, $\hat s_k=A_ks$, $\hat t_k=B_kt$ and
\[
    c_k:=\langle\hat u_k,\hat v_k\rangle,\quad
    m_k:=\langle\hat v_k,\hat s_k\rangle+\langle\hat u_k,\hat t_k\rangle,\quad
    n_k:=\langle\hat s_k,\hat t_k\rangle.
\]
Then $\langle A_kw,B_kz\rangle=c_k+m_k+n_k$, and
$\langle\nabla C_{\mathrm{bl}}(y),x-y\rangle=\sum_k2c_km_k$, so
\[
    D_{C_{\mathrm{bl}}}(x,y)=\sum_{k=1}^K\bigl((m_k+n_k)^2+2c_kn_k\bigr).
\]
Young's inequality gives
$(m_k+n_k)^2\leq(1+\alpha)m_k^2+2\kappa n_k^2$, since
$1+\alpha^{-1}=2\kappa$, and
$m_k^2\leq(1+\varrho)\langle\hat v_k,\hat s_k\rangle^2+(1+\varrho^{-1})\langle\hat u_k,\hat t_k\rangle^2$.
By Cauchy--Schwarz and Young's inequality,
$2\kappa n_k^2\leq2\kappa\norm{\hat s_k}^2\norm{\hat t_k}^2
\leq\kappa(\theta^2\norm{\hat s_k}^4+\theta^{-2}\norm{\hat t_k}^4)$ and
$2c_kn_k\leq\varrho'\norm{\hat v_k}^2\norm{\hat s_k}^2
+\varrho'^{-1}\norm{\hat u_k}^2\norm{\hat t_k}^2$. Summing gives
\eqref{eq:bilin_bound}.
\end{proof}

\subsection{\texorpdfstring{Proof of Corollary~\ref{cor:biquadratic}}{Proof of Corollary}}
\label{app:proof:cor:biquadratic}
\begin{proof}
For $R=1$, $\langle B_kv,A_ks\rangle^2=\norm{B_kv}^2\norm{A_ks}^2$, so the
quadratic coefficients add up to $\lambda_r$ and $\lambda_b$.
\end{proof}

\subsection{\texorpdfstring{Proof of Corollary~\ref{prop:pat_coupling_bound}}{Proof of Corollary}}
\label{app:proof:prop:pat_coupling_bound}
\begin{proof}
With $k=(j,i)$, $a_k=D_j^\top e_i$ and $b_k=e_i$,
$C_{\mathrm{bq}}=C_{\mathrm{AT}}$, and \eqref{eq:biquad_Q} becomes
\eqref{eq:pat_Q_split}; the factor $2$ counts the directions $j=1,2$.
Application of Corollary~\ref{cor:biquadratic} gives the bound.
\end{proof}

\subsection{\texorpdfstring{Proof of Proposition~\ref{prop:pat_pointwise}}{Proof of Proposition}}
\label{app:proof:prop:pat_pointwise}
\begin{proof}
By additivity of Bregman distances, \eqref{eq:pat_G_bound} and
Corollary~\ref{prop:pat_coupling_bound},
\[
D_g(x,y)\leq D_{h_{\log,u}}(w,u)+Q_{\Theta,y}(x)+D_{R_{\mathrm{AT}}}(z,v)
\leq D_{h_y}(x,y),
\]
where the last step adds $\frac\mu2\norm{w-u}^2$.
\end{proof}

\subsection{\texorpdfstring{Proof of Proposition~\ref{prop:pat_assumptions}}{Proof of Proposition}}
\label{app:proof:prop:pat_assumptions}
\begin{proof}
\begin{itemize}[leftmargin=*]
\item \emph{Assumption~\ref{A:AssumptionA}.}
(i) Since $a_i(u)\geq\delta>0$, $h_y$ is proper, lower semicontinuous and
convex with $\dom h_y=C$, so $\cdom h_y=\barc$. It is $C^1$ on the open set $C$,
so $\dom\partial h_y=C$. Hence $h_y\in\mathcal G(C)$.
(ii) $f$ is the indicator of the closed convex set
$[0,\infty)^N\times[0,1]^N$, hence proper and lower semicontinuous, and
$(\1,\1)\in\dom f\cap C$.
(iii) $G$ is lower semicontinuous, since $\mathcal D_{\mathrm{KL}}(y,\cdot)$
is lower semicontinuous on $\R$ for every $y\geq0$, and $C_{\mathrm{AT}}$,
$R_{\mathrm{AT}}$ are polynomials; hence $g$ is lower semicontinuous. By
Assumption~\ref{ass:pat_B}, $Bw>0$ for $w\in(0,\infty)^N$, so $g$ is finite
and $C^1$ on $C$; in particular $g$ is proper and $\dom h_y=C\subset\dom g$.
(iv) $\Psi\geq0$, so $v(\PPP)\geq0$.
\item \emph{Assumption~\ref{A:AssumptionB}.} (i) Since $Q_{\Theta,y}\geq0$, $R_{\mathrm{AT}}\geq0$ and
$-\log t\geq-t$, we have
$(h_y+\tau f)(w,z)\geq\frac\mu2\norm{w}^2-\langle a(u),w\rangle$ on
$\dom f=[0,\infty)^N\times[0,1]^N$. As $z$ is bounded on $\dom f$,
$\norm{(w,z)}\to\infty$ forces $\norm{w}\to\infty$, and the quadratic
lower bound gives supercoercivity.
(ii) Since $a_i(u)\geq\delta>0$, the term $-a_i(u)\log w_i$ tends to
$+\infty$ as $w_i\downarrow0$, so every minimizer of \eqref{D:OperT}
satisfies $w>0$; as the $z$-part of $C$ is $\R^N$, this gives
$T_\tau(y)\subset C$.
(iii) Proposition~\ref{prop:pat_pointwise} gives uniform relative
smoothness with $L=1$.
\item \emph{Assumption~\ref{A:AssumptionC}.} Fix a nonempty compact convex
set $K\subset C$ and let $\alpha_K:=\min_{x\in K}\min_iw_i>0$.
(i) The terms $\frac\mu2\norm{w}^2$ and $\frac{\gamma}{4\varepsilon}\norm{z-\1}^2$
of $h_y$ are strongly convex in $w$ and $z$ with moduli $\mu$ and
$\gamma/(2\varepsilon)$, and all other terms are convex; hence (i) holds
with $\sigma_K=\min\{\mu,\gamma/(2\varepsilon)\}$, independently of $y$.
(ii) For $x,y\in K$, the Hessian of the Burg term is
$\diag(a_i(u)/w_i^2)$ with $a_i(u)\leq\overline a_i$ and $w_i\geq\alpha_K$,
so
\[
    \norm{\nabla^2h_y(x)}_2\leq\max_i\frac{\overline a_i}{\alpha_K^2}+\mu+P_K
    +\norm{\nabla^2R_{\mathrm{AT}}}_2,
\]
where $P_K$ bounds the Hessian of $Q_{\Theta,y}(x)$, a polynomial in
$(y,x)$, on $K\times K$. This gives the Lipschitz bound with
$M_K$ equal to the right-hand side. Joint continuity of
$(y,x)\mapsto h_y(x)$ follows since the weights $a_i(u)$ are continuous
on $(0,\infty)^N$.
(iii) On $K$, Assumption~\ref{ass:pat_B} gives
$(Bw)_\ell\geq\alpha_K\sum_iB_{\ell i}>0$, so
$\nabla^2G(w)=\lambda B^\top\diag(Y_\ell/(Bw)_\ell^2)B$ is bounded on $K$;
$C_{\mathrm{AT}}$ and $R_{\mathrm{AT}}$ are polynomials, so their
Hessians are bounded on $K$ as well. Hence $\nabla g$ is Lipschitz
continuous on $K$.
\item \emph{KL property.} Fix $\bar x=(\bar w,\bar z)\in\dom{\widehat\Psi}$. Since
$G(\bar w)<\infty$, we have $(B\bar w)_\ell>0$ for every $\ell$ with
$Y_\ell>0$, and by continuity $(Bw)_\ell>0$ for these $\ell$ on a
neighborhood $U$ of $\bar x$. Let $\widetilde G$ be $G$ with
$\mathcal D_{\mathrm{KL}}(0,s)$ replaced by $s$ for all $s\in\R$. Then
$\widetilde G$ is real-analytic on $U$, since it involves $\log$ only at
positive arguments, and $G=\widetilde G$ on $U\cap\dom f$, since $Bw\geq0$
for $w\geq0$. Hence $\widehat\Psi=\widetilde G+C_{\mathrm{AT}}+R_{\mathrm{AT}}
+\delta_{[0,\infty)^N\times[0,1]^N}$ on $U$, where $C_{\mathrm{AT}}$ and
$R_{\mathrm{AT}}$ are polynomials and the indicator is that of a
semialgebraic set. Therefore, on a closed ball
$\overline{\mathbb B}\subset U$ around $\bar x$, the restriction of
$\widehat\Psi$ is subanalytic, has a closed domain and is continuous on
it. By \cite{BDL06}, such functions have the KL property; since $\bar x$ is
an interior point of the ball and the KL property is local, $\widehat\Psi$
has it at $\bar x$.
\end{itemize}
\end{proof}

\subsection{\texorpdfstring{Proof of Proposition~\ref{prop:nmf_upper}}{Proof of Proposition}}
\label{app:proof:prop:nmf_upper}
\begin{proof}
For $b(W,Z):=-\ang{Y}{WZ^\top}$, Cauchy--Schwarz applied column-wise gives
\[
D_b(x,y)=-\ang{Y}{ST^\top}
\leq\norm{Y}_2\norm{S}_F\norm{T}_F\leq\tfrac12\norm{Y}_2\bigl(\norm{S}_F^2+\norm{T}_F^2\bigr).
\] Adding
$D_{\frac12C_{\mathrm{bl}}}(x,y)\leq\frac12Q^{\mathrm{bl}}_{\Theta,y}(x)$
from Proposition~\ref{prop:bilinear} gives the claim.
\end{proof}

\subsection{\texorpdfstring{Proof of Proposition~\ref{prop:nmf_assumptions}}{Proof of Proposition}}
\label{app:proof:prop:nmf_assumptions}
\begin{proof}
Here $C=\barc=\R^d$.
\begin{itemize}[leftmargin=*]
\item \emph{Assumption~\ref{A:AssumptionA}.}
(i) Each $h_y$ is a convex polynomial, hence $C^1$ on $\R^d$ with
$\dom h_y=\dom\partial h_y=\R^d$; so $h_y\in\mathcal G(\R^d)$ and
$\cdom h_y=\barc$.
(ii) $f$ is a sum of lower semicontinuous functions, since
$\norm{\cdot}_0$ is lower semicontinuous and the nonnegative orthants are
closed; it is proper with $f(0)=0$, so $0\in\dom f\cap C$.
(iii) $g$ is a polynomial, hence finite and $C^1$ on $\R^d$, so
$\dom h_y\subset\dom g$.
(iv) $\Psi\geq0$, so $v(\PPP)\geq0$.
\item \emph{Assumption~\ref{A:AssumptionB}.}
(i) $h_y-\frac12\norm{Y}_2\norm{\cdot}^2$ is convex and $f\geq0$, so
$h_y+\tau f$ grows at least quadratically and is supercoercive, since
$Y\neq0$.
(ii) holds trivially since $C=\R^d$.
(iii) is Proposition~\ref{prop:nmf_upper} with $L=1$.
\item \emph{Assumption~\ref{A:AssumptionC}.}
(i) holds with $\sigma_B=\norm{Y}_2$ by the convexity of
$h_y-\frac12\norm{Y}_2\norm{\cdot}^2$.
(ii)--(iii) The maps $(y,x)\mapsto h_y(x)$ and $g$ are polynomials, so
$\nabla h_y$ and $\nabla g$ are Lipschitz continuous on compact sets,
uniformly in $y\in B$, and $(y,x)\mapsto h_y(x)$ is continuous.
\item \emph{KL property and convergence.} Since $\barc=\R^d$,
$\widehat\Psi=\Psi$, which is semialgebraic since $\norm{\cdot}_0$ is
semialgebraic \cite{BST14}, hence a KL function \cite{BDL06,BDLS07}. By
Proposition~\ref{prop:descent}, $\Psi(x^k)\leq\Psi(x^0)$, and
$\Psi\geq\frac\mu2\norm{x}^2$ on $\dom f$, so $(x^k)_{k\in\nn}$ is bounded;
$\omega(x^0)\subset C$ holds trivially. Hence
Theorem~\ref{thm:variable_bregman_convergence} applies.
\end{itemize}
\end{proof}

\section{Baseline methods}
\label{app:baselines}

\subsection{Fixed-kernel BPG}
\label{app:pat_fixed_bpg}\label{app:nmf_fixed_bpg}

\paragraph{Poisson--AT.}
Throughout, $C=(0,\infty)^N\times\R^N$ as in Section~\ref{sec:poisson_at}.
With $\overline a_i=\lambda\sum_{\ell:B_{\ell i}>0}Y_\ell+\delta$ as in
Section~\ref{subsec:pat_at_kernel}, let
\begin{equation}\label{eq:pat_hlog_fix}
    h_{\log}^{\mathrm{fix}}(w):=-\sum_{i=1}^N\overline a_i\log w_i,\qquad
    Q_\theta^{\mathrm{fix}}(w,z):=\sum_{j=1}^2\sum_{i=1}^N q_\theta((D_jw)_i,z_i),\quad
    q_\theta(r,b):=\tfrac{\theta^2}{3}r^4+r^2b^2+\tfrac{1}{3\theta^2}b^4 .
\end{equation}

\begin{lemma}\label{lem:pat_fixed_poisson}
Under Assumption~\ref{ass:pat_B}, $0\leq D_G(w,u)\leq
D_{h_{\log}^{\mathrm{fix}}}(w,u)$ for all $w,u\in(0,\infty)^N$.
\end{lemma}
\begin{proof}
For $\delta=0$, this is the bound Maj-2 of \cite[Proposition~5.2]{ACCPS2026};
the offset adds a nonnegative term, and $G$ is convex.
\end{proof}

\begin{proposition}\label{prop:pat_fixed_quartic}
For $\theta>0$, $q_\theta$ and $q_\theta-p$ with $p(r,b)=r^2b^2$ are
convex, so $D_{C_{\mathrm{AT}}}\leq D_{Q_\theta^{\mathrm{fix}}}$ on $C$.
\end{proposition}
\begin{proof}
With $s=\sqrt\theta r$ and $t=b/\sqrt\theta$,
$q_\theta=\frac16(s^4+t^4)+\frac1{12}((s+t)^4+(s-t)^4)$ and
$q_\theta-p=\frac13(s^4+t^4)$, which are sums of fourth powers of linear
functions. Hence $Q_\theta^{\mathrm{fix}}-C_{\mathrm{AT}}
=\sum_{j,i}(q_\theta-p)((D_jw)_i,z_i)$ is convex, and
Lemma~\ref{lem:relative_smoothness_equiv} with $L=1$ gives the bound.
\end{proof}

\begin{proposition}\label{prop:pat_fixed_relative}
Let $\lambda,\gamma,\varepsilon,\delta,\mu,\theta>0$. Then
\begin{equation}\label{eq:pat_fixed_kernel}
    h_{\mathrm{fix}}(w,z):=h_{\log}^{\mathrm{fix}}(w)+\tfrac{\mu}{2}\norm{w}^2
    +Q_\theta^{\mathrm{fix}}(w,z)+R_{\mathrm{AT}}(z)
\end{equation}
belongs to $\mathcal G(C)$, is strongly convex with modulus
$\min\{\mu,\gamma/(2\varepsilon)\}$, and $D_g\leq D_{h_{\mathrm{fix}}}$ on
$C$.
\end{proposition}
\begin{proof}
Adding the bounds of Lemma~\ref{lem:pat_fixed_poisson} and
Proposition~\ref{prop:pat_fixed_quartic} and the remainders of
$R_{\mathrm{AT}}$ and $\frac\mu2\norm{w}^2$ gives $D_g\leq D_{h_{\mathrm{fix}}}$ on
$C$. Since $\overline a_i>0$, the
Burg term $h_{\log}^{\mathrm{fix}}$ is $+\infty$ for
$w\notin(0,\infty)^N$, and the other terms are finite convex polynomials, so
$\dom h_{\mathrm{fix}}=C$. As $h_{\mathrm{fix}}$ is $C^1$ on the open set
$C$, $\dom{\partial h_{\mathrm{fix}}}=C$, and $h_{\mathrm{fix}}\in\mathcal
G(C)$. Strong convexity follows from $\frac\mu2\norm{w}^2$ and
$\frac{\gamma}{4\varepsilon}\norm{z-\1}^2$.
\end{proof}

BPG is Algorithm~\ref{alg:variable_bpg} with $h_y\equiv h_{\mathrm{fix}}$,
$L=1$ and $\tau\in(0,1)$. Since $Q_\theta^{\mathrm{fix}}$ couples $w$ and
$z$, the subproblem is solved jointly by a diagonally scaled proximal
gradient method with joint backtracking (logarithmic proximal map for
$w$, projection onto $[0,1]$ for $z$), started at $x^k$, until a KKT
tolerance or an iteration cap is reached.

\paragraph{$\ell_0$-regularized NMF.}
\begin{proposition}\label{prop:nmf_fixed_relative}
For $\theta_1,\theta_2>0$, the kernel $h_{\mathrm{fix}}$ in
\eqref{eq:nmf_fixed_kernel} is strongly convex with modulus $\norm{Y}_2\min\{\theta_2,\theta_2^{-1}\}$,
and $D_g\leq D_{h_{\mathrm{fix}}}$.
\end{proposition}
\begin{proof}
Let $x=(W,Z)$ be a point and $d=(S,T)$, with $S\in\R^{n_1\times R}$ and
$T\in\R^{n_2\times R}$, a direction. By
Lemma~\ref{lem:relative_smoothness_equiv}, it suffices to compare the
second derivatives of $g$ and $h_{\mathrm{fix}}$ at $x$ along $d$:
$\frac{d^2}{dt^2}g(x+td)|_{t=0}=\norm{SZ^\top+WT^\top}_F^2
+2\ang{WZ^\top-Y}{ST^\top}$. By Cauchy--Schwarz and Young's inequality,
the terms without $Y$ are at most
$3(\norm{S}_F^2\norm{Z}_F^2+\norm{W}_F^2\norm{T}_F^2)
\leq3\pi_{\theta_1}(x)\pi_{\theta_1}(d)$, which is bounded by the second
derivative
$3\pi_{\theta_1}(x)\pi_{\theta_1}(d)+6\ang{x}{\diag(\theta_1I,\theta_1^{-1}I)d}^2$
of $\frac34\pi_{\theta_1}^2$;
and $-2\ang{Y}{ST^\top}\leq\norm{Y}_2\pi_{\theta_2}(d)$, the second
derivative of $\frac12\norm{Y}_2\pi_{\theta_2}$. Strong convexity with
modulus $\norm{Y}_2\min\{\theta_2,\theta_2^{-1}\}$ follows from
$\pi_{\theta_2}$.
\end{proof}

% With
% $P^k:=\nabla g(x^k)-\tau^{-1}\nabla h_{\mathrm{fix}}(x^k)$, the BPG update
% minimizes
% $\ang{P^k}{x}+\frac{c_W}2\norm{W}_F^2+\frac{c_Z}2\norm{Z}_F^2
% +\frac{3}{4\tau}\pi_{\theta_1}(x)^2+f_0(x)$,
% with $c_W=\mu+\theta_2\norm{Y}_2/\tau$, $c_Z=\mu+\theta_2^{-1}\norm{Y}_2/\tau$
% and $f_0$ the $\ell_0$ penalties plus nonnegativity constraints. We solve
% it approximately by IHT with backtracking started at $x^k$.

\subsection{Alternating block methods}
\label{app:alternating}

\paragraph{Poisson--AT.}
The alternating methods update $w$ and then $z$. We write $i\pm e_j$ for
the next and previous pixel of $i$ in direction $j$ (periodic), so that
$(D_jw)_i=w_{i+e_j}-w_i$. The data term $G$ is $1$-smooth relative to
$h_{\log}^{\mathrm{fix}}$ (Lemma~\ref{lem:pat_fixed_poisson}). The
Hessian of $C_{\mathrm{AT}}(\cdot,z)$ is dominated by $\diag(m(z))$ with
$m_i(z):=4\sum_{j=1}^2(z_i^2+z_{i-e_j}^2)$. The Hessian of $g(w,\cdot)$ is dominated by
$\diag(2c(w)+\kappa_z)$ with $c_i(w):=\sum_j(D_jw)_i^2$ and
$\kappa_z:=16\gamma\varepsilon+\gamma/(2\varepsilon)$. BPALM \cite{AHGP2021} needs one kernel for both
blocks; we use
\[
h_{\mathrm{BPALM}}(w,z):=h_{\log}^{\mathrm{fix}}(w)+\tfrac\mu2\norm{w}^2
+2\textstyle\sum_{j=1}^2\sum_{i=1}^Nz_i^2\bigl(w_i^2+w_{i+e_j}^2\bigr)
+\tfrac{\kappa_z}{2}\norm{z}^2,
\]
relative to which $g$ is $(1,1)$-smooth, i.e., $h_{\mathrm{BPALM}}-g$ is convex in each block when the other block is fixed \cite{AHGP2021}. Its step is $\tau=(1+10^{-5})^{-1}$. A-BPALM \cite[Algorithm~2]{AHGP2021} uses the same
kernel and estimates the block constants by backtracking, starting at
$0.01$. BMME \cite{HPGAP2022} and TITAN \cite{HPG2023} use the block
kernels $h_{\log}^{\mathrm{fix}}(w)+\frac12\sum_i(m_i(z)+\mu)w_i^2$ and
$\frac12\sum_i(2c_i(w)+\kappa_z)z_i^2$. BMME evaluates the gradient and
the Bregman distance at an extrapolated point chosen by its line search
($\delta=0.9999$), whereas TITAN uses heavy-ball steps \cite[Sections~4.3--4.4]{HPG2023}
($\kappa=1$, $C=0.9999^2$, $\nu=1/2$).

\paragraph{$\ell_0$-regularized NMF.}
PALM treats $\frac\mu2(\norm{W}_F^2+\norm{Z}_F^2)$ as smooth and uses the
steps $\tau/L_W$, $\tau/L_Z$ with $L_W=\norm{Z^\top Z}_2+\mu$,
$L_Z=\norm{W^\top W}_2+\mu$; its proximal steps are hard thresholdings.
BPALM uses the kernel
$(\frac{1}{2}\norm{W}_F^2+1)(\frac{1}{2}\norm{Z}_F^2+1)$ of
\cite{AHGP2021}, relative to which $g$
is $(2,2)$-smooth (see \cite{AHGP2021}). A-BPALM starts its estimates at $0.01$ times this
value. BMME and TITAN take the steps of PALM from the extrapolated point
$x_i^k+\beta_i^k(x_i^k-x_i^{k-1})$. BMME chooses $\beta_i^k$ by the line
search of \cite{HPGAP2022} with $\delta=0.9999$; TITAN uses the
extrapolation rule of \cite{HPG2023} with $\kappa=1.0001$, $C=0.9999^2$ and
$\nu=1/2$.

\section{Additional results}
\subsection{Complete parameter grids}
\label{subsec:v2_optimal_params}

Tables~\ref{tab:v2_grid_50}--\ref{tab:v2_grid_5000} list the final
PSNR of the seven Poisson--AT solvers for every $\lambda$, and
Table~\ref{tab:v2_grid_tv} the Poisson--TV results for every ratio
$\alpha/\lambda$. The best value in each column is in bold.
Tables~\ref{tab:v2_obj_grid_50}--\ref{tab:v2_obj_grid_5000} list the
corresponding final objective values of the Poisson--AT solvers. Since
the objective depends on $\lambda$, these values can only be compared
within a row, and the lowest value in each row is in bold.

\begin{table}[htbp]
\centering
\caption{Final PSNR (dB) after 1000 iterations at $E=50$
($\gamma=0.005$, $\varepsilon=0.2$).}
\label{tab:v2_grid_50}
\small
\begin{tabular}{l rrrrrrr}
\toprule
$\lambda$ & VBPG-WB & VBPG & BPG & BPALM & A-BPALM & BMME & TITAN\\
\midrule
0.001 & 26.53 & 26.51 & 24.16 & 23.47 & 23.51 & 24.94 & 23.58\\
0.002 & 28.58 & 28.60 & 26.57 & 25.23 & 24.78 & 25.27 & 24.53\\
0.003 & \textbf{29.15} & 29.07 & 27.81 & 26.60 & 27.96 & 25.58 & 24.86\\
0.004 & 29.01 & \textbf{29.15} & 28.22 & 27.66 & \textbf{28.44} & 25.69 & 25.20\\
0.005 & 28.61 & 28.94 & \textbf{28.37} & \textbf{28.11} & 27.41 & \textbf{25.74} & \textbf{25.50}\\
\bottomrule
\end{tabular}
\end{table}

\begin{table}[htbp]
\centering
\caption{Final PSNR (dB) after 1000 iterations at $E=500$
($\gamma=0.005$, $\varepsilon=0.2$).}
\label{tab:v2_grid_500}
\small
\begin{tabular}{l rrrrrrr}
\toprule
$\lambda$ & VBPG-WB & VBPG & BPG & BPALM & A-BPALM & BMME & TITAN\\
\midrule
0.0005 & 31.71 & 31.59 & \textbf{29.83} & 29.54 & \textbf{30.83} & 26.47 & 25.77\\
0.001 & \textbf{32.26} & \textbf{32.18} & 29.45 & \textbf{29.74} & 29.06 & 27.26 & 27.26\\
0.002 & 32.15 & 32.11 & 28.92 & 29.22 & 29.16 & 28.75 & 28.25\\
0.004 & 31.73 & 31.88 & 28.45 & 28.63 & 30.36 & \textbf{29.74} & \textbf{28.27}\\
0.008 & 30.44 & 30.52 & 28.02 & 28.11 & 30.30 & 29.05 & 27.93\\
\bottomrule
\end{tabular}
\end{table}

\begin{table}[htbp]
\centering
\caption{Final PSNR (dB) after 1000 iterations at $E=5000$
($\gamma=0.005$, $\varepsilon=0.2$).}
\label{tab:v2_grid_5000}
\small
\begin{tabular}{l rrrrrrr}
\toprule
$\lambda$ & VBPG-WB & VBPG & BPG & BPALM & A-BPALM & BMME & TITAN\\
\midrule
0.0001 & 35.21 & 34.98 & \textbf{29.92} & \textbf{29.93} & 29.39 & 27.49 & 27.41\\
0.0002 & 36.13 & 36.04 & 29.21 & 29.39 & 29.60 & 29.02 & 28.49\\
0.0004 & 38.85 & 38.66 & 28.81 & 28.91 & 30.74 & 30.69 & \textbf{28.65}\\
0.0008 & 39.56 & 39.31 & 28.43 & 28.49 & 33.08 & \textbf{31.04} & 28.36\\
0.0016 & \textbf{39.58} & \textbf{39.52} & 28.16 & 28.20 & \textbf{35.37} & 30.98 & 28.11\\
0.0032 & 38.08 & 37.87 & 27.97 & 27.99 & 34.83 & 30.54 & 27.94\\
\bottomrule
\end{tabular}
\end{table}

\begin{table}[htbp]
\centering
\caption{Final objective values after 1000 iterations at $E=50$
($\gamma=0.005$, $\varepsilon=0.2$).}
\label{tab:v2_obj_grid_50}
\small
\begin{tabular}{l rrrrrrr}
\toprule
$\lambda$ & VBPG-WB & VBPG & BPG & BPALM & A-BPALM & BMME & TITAN\\
\midrule
0.001 & \textbf{13.6730} & 13.6793 & 14.8196 & 14.7411 & 14.2815 & 13.7757 & 14.2834\\
0.002 & \textbf{22.0426} & 22.0435 & 23.3548 & 23.4921 & 22.7883 & 22.3261 & 22.8575\\
0.003 & 30.4379 & \textbf{30.4349} & 31.4336 & 31.8516 & 30.6296 & 30.8587 & 31.4052\\
0.004 & 38.7664 & \textbf{38.7591} & 39.6786 & 40.1335 & 38.9421 & 39.2860 & 39.7978\\
0.005 & \textbf{47.0253} & 47.0278 & 47.9316 & 48.3618 & 47.5319 & 47.6067 & 48.1390\\
\bottomrule
\end{tabular}
\end{table}

\begin{table}[htbp]
\centering
\caption{Final objective values after 1000 iterations at $E=500$
($\gamma=0.005$, $\varepsilon=0.2$).}
\label{tab:v2_obj_grid_500}
\small
\begin{tabular}{l rrrrrrr}
\toprule
$\lambda$ & VBPG-WB & VBPG & BPG & BPALM & A-BPALM & BMME & TITAN\\
\midrule
0.0005 & 9.3256 & \textbf{9.3245} & 10.1184 & 10.6118 & 9.3742 & 9.9616 & 10.4518\\
0.001 & \textbf{13.3564} & 13.3620 & 14.6595 & 14.9162 & 13.5588 & 14.1945 & 14.9177\\
0.002 & \textbf{21.0531} & 21.0547 & 23.4245 & 23.6164 & 21.3337 & 21.8017 & 23.5217\\
0.004 & \textbf{35.9860} & 35.9881 & 39.8370 & 39.9828 & 36.2789 & 37.0928 & 39.8638\\
0.008 & \textbf{65.1228} & 65.1271 & 71.2993 & 71.4043 & 65.3961 & 67.3770 & 71.3305\\
\bottomrule
\end{tabular}
\end{table}

\begin{table}[htbp]
\centering
\caption{Final objective values after 1000 iterations at $E=5000$
($\gamma=0.005$, $\varepsilon=0.2$).}
\label{tab:v2_obj_grid_5000}
\small
\begin{tabular}{l rrrrrrr}
\toprule
$\lambda$ & VBPG-WB & VBPG & BPG & BPALM & A-BPALM & BMME & TITAN\\
\midrule
0.0001 & \textbf{6.3183} & 6.3206 & 7.6298 & 7.9146 & 6.5346 & 7.0784 & 7.8899\\
0.0002 & \textbf{7.2082} & 7.2090 & 9.5804 & 9.7801 & 7.5847 & 7.9738 & 9.6431\\
0.0004 & \textbf{8.7723} & 8.7746 & 12.5256 & 12.6790 & 9.1426 & 10.3461 & 12.5562\\
0.0008 & \textbf{11.7526} & 11.7574 & 17.4558 & 17.5594 & 12.0506 & 14.9696 & 17.5043\\
0.0016 & \textbf{17.5275} & 17.5329 & 26.4570 & 26.5255 & 17.7193 & 21.0037 & 26.4933\\
0.0032 & \textbf{28.7869} & 28.8079 & 43.6582 & 43.7104 & 29.1513 & 33.2371 & 43.6759\\
\bottomrule
\end{tabular}
\end{table}

\begin{table}[htbp]
\centering
\caption{PSNR (dB) of Poisson--TV \eqref{eq:v2_tv} at convergence or after 30000 iterations.}
\label{tab:v2_grid_tv}
\small
\begin{tabular}{l rrr}
\toprule
$\alpha/\lambda$ & $E=50$ & $E=500$ & $E=5000$\\
\midrule
4 & 28.74 & 31.22 & 33.28\\
8 & \textbf{28.87} & \textbf{31.94} & 34.26\\
16 & 28.18 & 31.79 & \textbf{34.43}\\
32 & 26.57 & 31.18 & 34.09\\
64 & 24.28 & 30.29 & 33.49\\
\bottomrule
\end{tabular}
\end{table}

\clearpage
\subsection{Reconstructions and edge fields}
\label{subsec:v2_recon}

\begin{figure}[!htb]
\centering
\includegraphics[width=\linewidth]{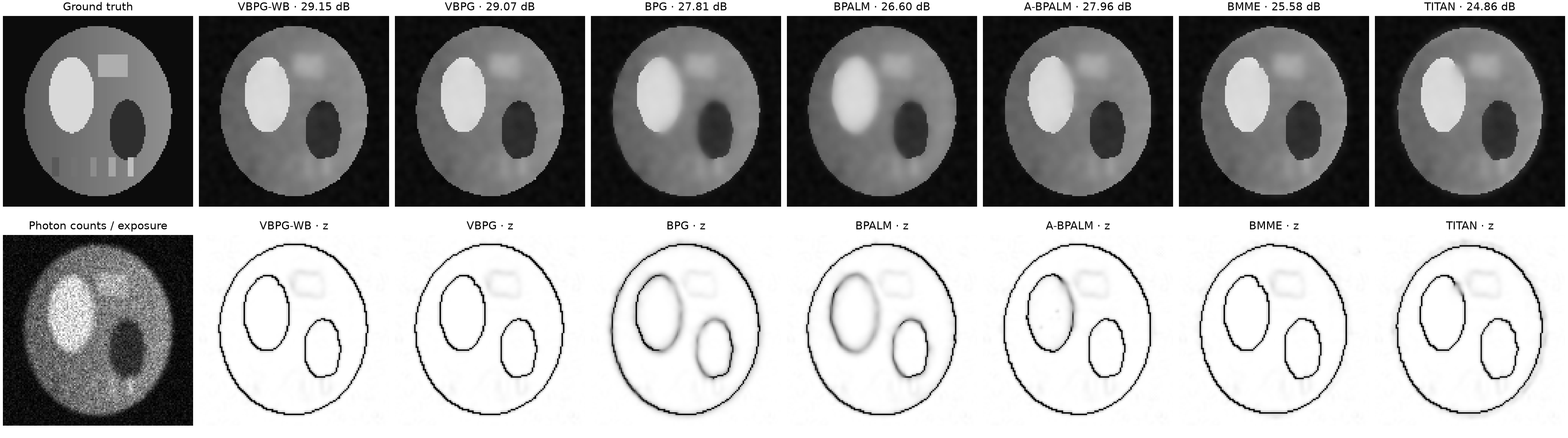}
\caption{Reconstructions and edge fields at $128\times128$, $E=50$,
$\lambda=0.003$.}
\label{fig:v2_recon_128_E50}
\end{figure}

\begin{figure}[!htb]
\centering
\includegraphics[width=\linewidth]{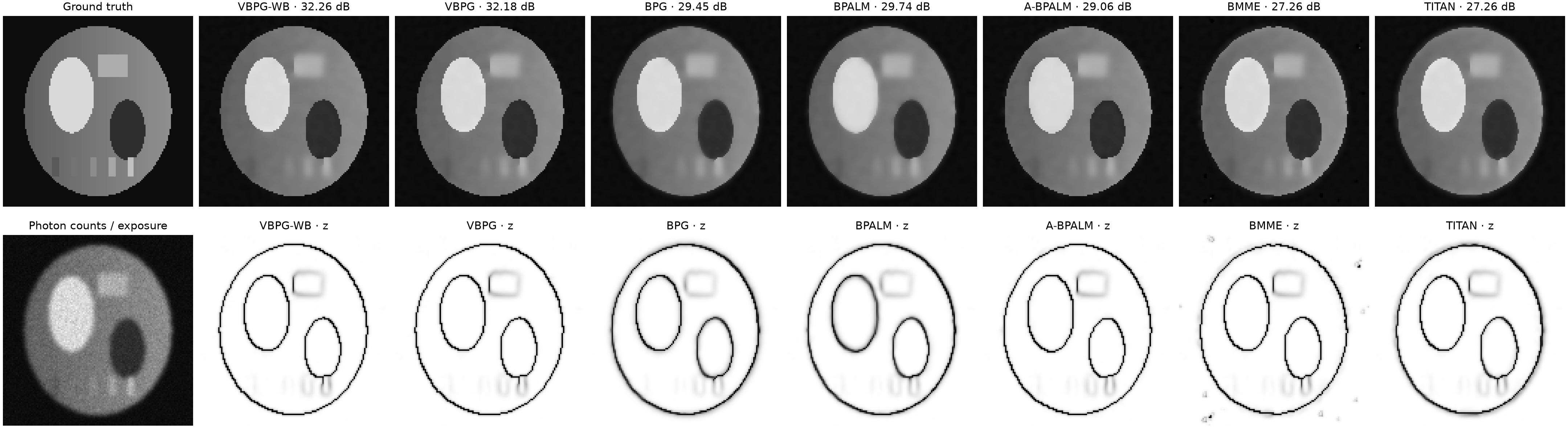}
\caption{Reconstructions and edge fields at $128\times128$, $E=500$,
$\lambda=0.001$.}
\label{fig:v2_recon_128_E500}
\end{figure}

\begin{figure}[!htb]
\centering
\includegraphics[width=\linewidth]{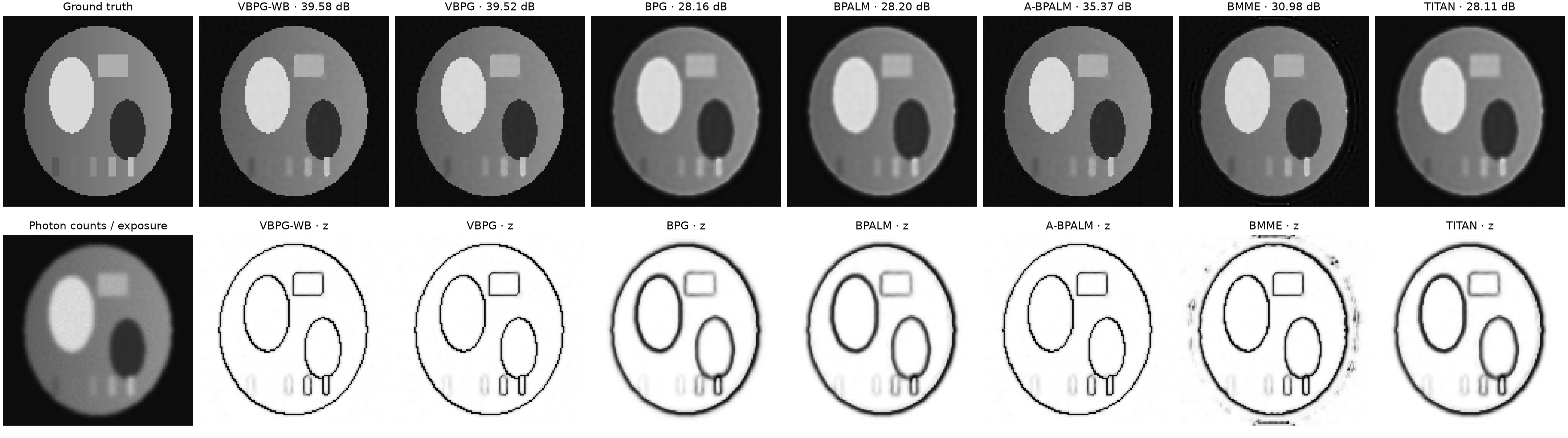}
\caption{Reconstructions and edge fields at $128\times128$, $E=5000$,
$\lambda=0.0016$.}
\label{fig:v2_recon_128_E5000}
\end{figure}

Figures~\ref{fig:v2_recon_128_E50}--\ref{fig:v2_recon_128_E5000} show
the reconstructions after $1000$ iterations for the runs of
Figures~\ref{fig:v2_conv_128_E50}--\ref{fig:v2_conv_128_E5000}. In each
figure, the first column shows the ground truth above the photon counts
divided by the exposure. The remaining columns show each method's
reconstruction with its PSNR above the corresponding edge field $z$,
for VBPG-WB, VBPG, BPG and the alternating methods BPALM, A-BPALM, BMME and TITAN.
Dark values of $z$ indicate estimated edges.

\end{document}